\documentclass[12pt]{amsart}
\usepackage[T1]{fontenc}
\usepackage{lmodern}
\usepackage{amsmath,amssymb,mathtools,amsthm}
\usepackage[margin=1.2in]{geometry}
\usepackage{microtype}
\usepackage{enumitem}
\usepackage{needspace}
\usepackage{tikz-cd}
\usepackage{xurl}
\usepackage{xcolor}
\usepackage[hidelinks]{hyperref}
\usepackage{comment}
\hypersetup{pdftitle={Differential forms on F-singularities},
  pdfauthor={Tatsuro Kawakami}}
\setlist[enumerate]{label=\textup{(\arabic*)},leftmargin=*}
\setlist[itemize]{leftmargin=*}
\allowdisplaybreaks[1]
\hypersetup{
  colorlinks=true,
  citecolor=blue,
  linkcolor=blue,
  urlcolor=blue
}

\newcommand{\longhookrightarrow}{\xhookrightarrow{}}

\newcommand{\sO}{\mathcal O}
\newcommand{\A}{\mathbb A}
\newcommand{\T}{\mathcal T}
\newcommand{\sH}{\mathcal H}
\newcommand{\sHom}{\mathcal Hom}

\newcommand{\Q}{\mathbb Q}
\newcommand{\Z}{\mathbb Z}

\newcommand{\m}{\mathfrak m}
\newcommand{\n}{\mathfrak n}
\newcommand{\p}{\mathfrak p}

\DeclareMathOperator{\Spec}{Spec}

\DeclareMathOperator{\Ext}{Ext}
\DeclareMathOperator{\im}{im}
\DeclareMathOperator{\id}{id}

\DeclareMathOperator{\Soc}{Soc}
\DeclareMathOperator{\Tr}{Tr}

\theoremstyle{plain}
\newtheorem{thm}{Theorem}[section]
\newtheorem{prop}[thm]{Proposition}
\newtheorem{lem}[thm]{Lemma}
\newtheorem{cor}[thm]{Corollary}
\newtheorem*{cl}{Claim}
\newtheorem{theo}{Theorem}

\newtheorem{COR}[theo]{Corollary}
\newtheorem{PROP}[theo]{Proposition}
\theoremstyle{definition}
\newtheorem*{question}{Question}

\theoremstyle{definition}
\newtheorem{defn}[thm]{Definition}

\theoremstyle{remark}
\newtheorem{rem}[thm]{Remark}

\numberwithin{equation}{section}

\title[Differential forms on $F$-singularities]{Differential forms on $F$-singularities}
\author{Tatsuro Kawakami}
\address{Graduate School of Mathematical Sciences, University of Tokyo,
3-8-1 Komaba, Meguro-ku, Tokyo 153-8914, Japan}
\email{tatsurokawakami0@gmail.com}
\date{}

\begin{document}
\begin{abstract}
In this paper, we establish optimal logarithmic extension
theorems, valid uniformly in positive characteristic,
for $F$-pure, strongly $F$-regular, $F$-injective,
and $F$-rational singularities.

Using Cartier contractions and purely inseparable covers,
we descend the surjectivity of the top-degree reflexive
Cartier operator to lower degrees, establishing
logarithmic extension for $(d-1)$-forms on $d$-dimensional
$F$-pure pairs and for one-forms on $F$-rational
varieties that are $F$-pure in codimension two.
We also establish logarithmic extension in all degrees
for $F$-injective surfaces.

We construct counterexamples in arbitrary positive
characteristic and determine the precise ranges of
degrees in which logarithmic extension holds uniformly
in positive characteristic for these classes of
singularities.

As applications, we establish Akizuki--Nakano vanishing
for reflexive differential forms on globally $F$-split
threefolds under suitable assumptions, deduce the
unobstructedness and liftability to the ring of Witt
vectors of globally $F$-split Fano threefolds with only
isolated complete intersection singularities, and prove
that $F$-pure pairs with locally free logarithmic tangent
sheaves are locally Frobenius liftable.
\end{abstract}
\maketitle

\setcounter{tocdepth}{2}
\tableofcontents

\section{Introduction}

Let $X$ be a normal variety over a perfect field of
arbitrary characteristic.
A differential form on the smooth locus of $X$ defines
a rational differential form on every birational model
of $X$.
What kinds of poles can this form acquire along
exceptional divisors?
This is known as the extension problem for differential
forms.
The problem has a long history and has been extensively
studied using a variety of techniques, including Hodge
theory and the minimal model program
(see, for example,
\cite{SvS85, Flenner88, Namikawa, GKK, GKKP, KS21, Par23, Tig23}).

There are two main versions of the extension problem:
logarithmic extension, where logarithmic poles along
exceptional divisors are allowed, and regular extension,
where no poles are allowed.
While the latter is of particular importance in
applications, it is known to fail in positive
characteristic even for toric singularities
\cite[Proposition 1.5]{Langer19}
\cite[Example 10.2]{Gra}.
For this reason, we focus exclusively on logarithmic
extension in this paper.

\begin{defn}\label{def:log extension}
Let $X$ be a normal variety over a perfect field $k$,
let $D$ be a reduced divisor on $X$, and let $i\geq 0$
be an integer.
We say that $(X,D)$ satisfies \emph{logarithmic extension
for $i$-forms} if the natural inclusion
\[
 f_*\Omega_Y^{[i]}(\log(E+f_*^{-1}D))
 \longhookrightarrow \Omega_X^{[i]}(\log D)
\]
is surjective for every proper birational morphism
$f\colon Y\to X$ from a normal variety $Y$, where $E$
denotes the reduced exceptional divisor of $f$ and
$f_*^{-1}D$ denotes the strict transform of $D$.
Here $\Omega_X^{[i]}(\log D)$ and
$\Omega_Y^{[i]}(\log(E+f_*^{-1}D))$ denote the sheaves
of reflexive logarithmic $i$-forms on $X$ and $Y$,
respectively.
When $D=0$, we simply say that $X$ satisfies
logarithmic extension for $i$-forms.
\end{defn}

\subsection{The Kebekus--Schnell descent phenomenon}

A central motivation for this paper is the descent theorem
for differential forms established by Kebekus--Schnell
\cite[Theorem 1.5]{KS21}.
They discovered the remarkable phenomenon that
logarithmic extension for top-degree forms implies
logarithmic extension for forms of all degrees.
\footnote{Their result is in fact more general:
logarithmic extension for $i$-forms implies logarithmic
extension for forms of all lower degrees.
They also establish the corresponding descent theorem
for regular extension
\cite[Theorem 1.4]{KS21}.}

In this paper, we investigate an analogue of this descent
phenomenon in positive characteristic.
The statement, however, does not carry over directly to
positive characteristic, as logarithmic extension for
one-forms can fail even for rational double points
\cite{Gra}, despite logarithmic extension holding
for top-degree forms.
Thus, we first need to find an appropriate formulation
of the descent problem in positive characteristic.

To this end, we make the following observation.
In characteristic zero, for a normal Cohen--Macaulay
variety $X$ of dimension $d$, logarithmic extension
for $d$-forms is equivalent to $X$ having Du Bois
singularities \cite{KSS10}.
On the other hand, in positive characteristic,
$F$-injective singularities are regarded as counterparts
of Du Bois singularities.
When the variety is Cohen--Macaulay, $F$-injectivity is
equivalent to the surjectivity of the Frobenius trace map.
Thus, the surjectivity of the natural inclusion
\[
f_*\omega_Y(E)\longhookrightarrow\omega_X
\]
associated with a log resolution $f\colon Y\to X$
with reduced exceptional divisor $E$ in characteristic
zero corresponds to that of the Frobenius trace map
\[
F_*\omega_X\longrightarrow\omega_X
\]
in positive characteristic.

Since the Frobenius trace map is nothing but the pushforward
of the top-degree Cartier operator from the smooth locus,
it is natural to regard the surjectivity of the $i$-th
reflexive Cartier operator, defined as the pushforward
of the $i$-th Cartier operator from the smooth locus,
as a positive characteristic counterpart of logarithmic
extension for $i$-forms.

Indeed, motivated by this observation, the author
established the following criterion for logarithmic
extension in positive characteristic.

\begin{thm}[{\cite[Theorem A]{Kaw4}}]\label{thm:Kaw4}
Let $X$ be a normal variety over a perfect field of
characteristic $p>0$ and let $D$ be a reduced divisor
on $X$.
Fix $i\geq 0$.
If the $i$-th reflexive Cartier operator
\[
Z\Omega_X^{[i]}(\log D)\xlongrightarrow{C}
\Omega_X^{[i]}(\log D)
\]
is surjective, then the natural inclusion
\[
f_*\Omega_Y^{[i]}(\log(E+f_*^{-1}D))
\longhookrightarrow \Omega_X^{[i]}(\log D)
\]
is surjective for every proper birational morphism
$f\colon Y\to X$ from a normal variety $Y$,
where $E$ denotes the reduced exceptional divisor of $f$.
\end{thm}

In light of this criterion, we propose the following
formulation of the Kebekus--Schnell descent problem
in positive characteristic.

\begin{question}
To what extent, and under what additional assumptions,
can the surjectivity of the top-degree reflexive Cartier
operator be descended to lower degrees?
\end{question}

By investigating this question, we seek to understand
the validity of logarithmic extension for various
classes of $F$-singularities.
In fact, for the four major classes of $F$-singularities,
namely, strongly $F$-regular, $F$-pure, $F$-rational,
and $F$-injective singularities, our investigation leads
to a complete determination of the degrees in which
logarithmic extension holds uniformly in positive
characteristic.

In characteristic zero, Kebekus--Schnell establish their
descent theorem using Saito's theory of mixed Hodge modules.
In contrast, our approach to descent relies on techniques
specific to positive characteristic, exploiting purely
inseparable morphisms, with the Frobenius morphism
playing a central role.

\subsection{Extension theorems in positive characteristic}

We first consider $F$-pure singularities.
$F$-purity is equivalent to the local split surjectivity
of the top-degree reflexive Cartier operator and is
regarded as a positive characteristic counterpart of
log canonical singularities.

\begin{theo}[Theorem~\ref{thm:d-1}]\label{Introthm:d-1}
Let $X$ be a normal variety of dimension $d\geq 2$ and
let $D$ be a reduced divisor on $X$.
Suppose that $(X,D)$ is $F$-pure, i.e., the top-degree
reflexive Cartier operator
\[
F_*\omega_X(D)
\xlongrightarrow{C}\omega_X(D)
\]
is locally split surjective.
Then the $(d-1)$-st reflexive Cartier operator
\[
Z\Omega_X^{[d-1]}(\log D)
\xlongrightarrow{C}\Omega_X^{[d-1]}(\log D)
\]
is surjective, and consequently $(X,D)$ satisfies
logarithmic extension for $(d-1)$-forms.
\end{theo}

The key idea of the proof is to use the contraction
operator of Bezrukavnikov--Kaledin
\cite{Bezrukavnikov-Kaledin}, which is compatible with
the Cartier operator, to descend the local split
surjectivity of the top-degree reflexive Cartier
operator to the surjectivity of the $(d-1)$-st
reflexive Cartier operator.

As we will see in Theorem~\ref{Introthm:counterexample},
apart from top-degree forms, degree $d-1$ is the only
positive degree in which logarithmic extension for
$F$-pure singularities holds uniformly in positive
characteristic.
Thus, without additional assumptions, the descent of
surjectivity cannot in general be continued beyond
degree $d-1$.
Furthermore, Theorem~\ref{Introthm:counterexample}
shows that logarithmic extension for $F$-injective
singularities can fail even in degree $d-1$.
This demonstrates that the local split surjectivity of
the top-degree reflexive Cartier operator in
Theorem~\ref{Introthm:d-1} cannot simply be replaced
by its surjectivity.
The proof of Theorem~\ref{Introthm:d-1} sheds light on
the reasons behind both of these limitations.

We next investigate whether the surjectivity of the
reflexive Cartier operator can be descended to lower
degrees under stronger assumptions.
Indeed, under the additional assumption of
$F$-rationality, we can descend the surjectivity
further to degree one.
$F$-rationality, which is regarded as a positive
characteristic counterpart of rational singularities,
ensures that, locally, sufficiently high iterates of
the Frobenius trace map remain surjective even after
restricting their domains to the product of the
canonical module with an arbitrary nonzero ideal.

In fact, to descend the surjectivity to degree one,
it suffices to assume $F$-purity in codimension two
rather than on the whole variety.

\begin{theo}[{Theorems~\ref{thm:d-1} and \ref{thm:SFR}}]
\label{Introthm:SFR}
Let $X$ be an $F$-rational variety of dimension $d\geq 2$.
Suppose that $X$ is $F$-pure in codimension two.
Then the first reflexive Cartier operator
\[
Z\Omega_X^{[1]}\xlongrightarrow{C}\Omega_X^{[1]}
\]
is surjective, and consequently $X$ satisfies
logarithmic extension for one-forms.

In particular, if $X$ is $F$-pure and $F$-rational,
then the $i$-th reflexive Cartier operator is
surjective for each $i\in\{1,d-1,d\}$, and consequently
$X$ satisfies logarithmic extension in these degrees.
\end{theo}

The key idea of the proof is to carry out the descent
of the surjectivity of the reflexive Cartier operator
on suitable purely inseparable covers.
On these covers, we start with the surjectivity of
the $(d-1)$-st reflexive Cartier operator established
in Theorem~\ref{Introthm:d-1}.
We then directly exploit the characterization of
$F$-rationality in terms of the Frobenius trace map
to obtain the surjectivity of the first reflexive
Cartier operator on $X$.

Strongly $F$-regular singularities are regarded as
positive characteristic counterparts of klt
singularities.
Since strong $F$-regularity implies both $F$-purity
and $F$-rationality, Theorem~\ref{Introthm:SFR}
recovers the logarithmic extension theorem for
one-forms on strongly $F$-regular varieties,
which was already established in
\cite{Kawakami-Sato}.
The two proofs, however, are fundamentally different:
the proof in \cite{Kawakami-Sato} relies on the
classification of surface singularities arising in
codimension two and arguments from the minimal model
program, whereas our proof takes place entirely on
$X$ and its purely inseparable covers, avoiding both
the classification of singularities and the use of
the minimal model program.

As we will see in Theorem~\ref{Introthm:counterexample},
the degrees $1$, $d-1$, and $d$ are precisely the
positive degrees in which logarithmic extension for
strongly $F$-regular singularities holds uniformly
in positive characteristic.
Moreover, neither $F$-purity nor $F$-rationality alone
is sufficient in general to guarantee logarithmic
extension for one-forms.
Our proof makes essential use of the characterizations
of both $F$-purity and $F$-rationality in terms of
the Frobenius trace map, making transparent the
respective roles of these two assumptions.

Finally, we turn to $F$-injective singularities.
As we will see in Theorem~\ref{Introthm:counterexample},
in every positive characteristic and every dimension
$d\geq 3$, there exists an $F$-injective variety on which
logarithmic extension fails in every intermediate degree.
Since $F$-injectivity implies the surjectivity of
the top-degree reflexive Cartier operator, these
examples show that, in dimension at least three,
the surjectivity of the top-degree reflexive Cartier
operator alone does not suffice to descend
surjectivity to lower degrees.
In dimension two, however, such a descent is possible.

\begin{theo}[Theorem~\ref{thm:surface}]
\label{Introthm:surface}
Let $X$ be a normal surface.
Suppose that $X$ is $F$-injective, i.e., the top-degree
reflexive Cartier operator
\[
F_*\omega_X\xlongrightarrow{C}\omega_X
\]
is surjective.
Then the first reflexive Cartier operator
\[
Z\Omega_X^{[1]}\xlongrightarrow{C}\Omega_X^{[1]}
\]
is surjective, and consequently $X$ satisfies
logarithmic extension for one-forms.
\end{theo}

Since $F$-purity, $F$-rationality, and strong
$F$-regularity all imply $F$-injectivity,
Theorem~\ref{Introthm:surface} establishes
logarithmic extension in all degrees for all four
classes of $F$-singularities in dimension two.

Among the previous results on logarithmic extension
for surface $F$-singularities, logarithmic extension
for $F$-pure surfaces was already known
\cite{Hirokado, Gra, Kaw6, Kawakami-Takamatsu}.
The previous proofs in arbitrary characteristic
rely, at some stage, on the classification of surface
singularities, including detailed results on
$F$-pure rational double points.
In contrast, our proof directly exploits the definition
of $F$-injectivity and is short and classification-free.

Combining Theorem~\ref{Introthm:surface} with a
local cohomological argument, we further establish
logarithmic extension for one-forms on isolated
$F$-injective singularities of arbitrary dimension
(Corollary~\ref{cor:isolated}).

\subsection{Optimality and counterexamples}

As discussed above, the following theorem shows that
our positive results are optimal in several respects.

\begin{theo}[Corollary~\ref{cor:counterexample}]
\label{Introthm:counterexample}
Let $k$ be an algebraically closed field of
characteristic $p>0$.
\begin{enumerate}
\item For every $d\geq 2p-1$, there exists an $F$-pure
      $d$-fold over $k$ on which logarithmic extension
      fails in every degree $p-1\leq i\leq d-p$.
\item For every $d\geq 2p$, there exists a strongly
      $F$-regular $d$-fold over $k$ on which logarithmic
      extension fails in every degree
      $p\leq i\leq d-p$.
\item For every $d\geq 3$, there exists an $F$-rational
      $d$-fold over $k$ on which logarithmic extension
      fails in every degree $1\leq i\leq d-1$.
\item There exists an $F$-rational $3$-fold over $k$
      with an isolated singularity on which logarithmic
      extension fails for two-forms.
\end{enumerate}
\end{theo}

In particular, taking $p=2$ in (1) and (2), we obtain
$F$-pure singularities of every dimension $d\geq 3$
for which logarithmic extension fails in every degree
$1\leq i\leq d-2$, and strongly $F$-regular
singularities of every dimension $d\geq 4$ for which
logarithmic extension fails in every degree
$2\leq i\leq d-2$.
Taken together, the above results give a sharp answer
to \cite[Question~1.7]{Gra} by determining the precise
range of degrees in which logarithmic extension
holds uniformly in positive characteristic for
$F$-pure and strongly $F$-regular varieties.
On the other hand, combining \cite[Theorem C]{Kaw8}
with Theorem~\ref{Introthm:d-1}, we see that
$\Q$-Gorenstein $F$-pure threefolds in characteristic
$p>5$ satisfy logarithmic extension in all degrees.
Thus, in dimension three, $\Q$-Gorenstein $F$-pure
counterexamples to logarithmic extension can occur
only in characteristics two, three, and five.

Since the surjectivity of the reflexive Cartier operator
implies logarithmic extension, the above counterexamples
also exhibit the failure of surjectivity of the reflexive
Cartier operators in the corresponding degrees.

Thus, for each of the classes of $F$-singularities
considered in this paper, the range of degrees in which
logarithmic extension holds uniformly in positive
characteristic coincides with the range in which the
corresponding reflexive Cartier operators are
surjective uniformly in positive characteristic.

This suggests that the surjectivity of the reflexive
Cartier operator is a natural positive characteristic
counterpart of logarithmic extension.
Nevertheless, our counterexamples show that the
Kebekus--Schnell descent phenomenon fails in positive
characteristic even at the level of the reflexive
Cartier operator.

The following table summarizes the optimal ranges of
degrees for logarithmic extension.
The symbol $\checkmark$ indicates that logarithmic
extension holds for all varieties of the indicated
class and dimension in every positive characteristic,
whereas $\times$ indicates that a counterexample
exists in at least one positive characteristic.
In fact, counterexamples exist in characteristic two
in all the cases marked with $\times$.

\[
\renewcommand{\arraystretch}{1.3}
\begin{array}{l|cc|ccc|cccccc}
 & \multicolumn{2}{c|}{d=2}
 & \multicolumn{3}{c|}{d=3}
 & \multicolumn{6}{c}{d\geq4}\\
\text{Degree}
 & 1 & 2
 & 1 & 2 & 3
 & 1 & 2 & \cdots & d-2 & d-1 & d\\
\hline
\text{Strongly $F$-regular}
 & \checkmark & \checkmark
 & \checkmark & \checkmark & \checkmark
 & \checkmark & \times & \cdots & \times
 & \checkmark & \checkmark\\
\text{$F$-pure}
 & \checkmark & \checkmark
 & \times & \checkmark & \checkmark
 & \times & \times & \cdots & \times
 & \checkmark & \checkmark\\
\text{$F$-rational}
 & \checkmark & \checkmark
 & \times & \times & \checkmark
 & \times & \times & \cdots & \times
 & \times & \checkmark\\
\text{$F$-injective}
 & \checkmark & \checkmark
 & \times & \times & \checkmark
 & \times & \times & \cdots & \times
 & \times & \checkmark
\end{array}
\]

\subsection{Applications}

\subsubsection{Akizuki--Nakano vanishing and
deformations of Fano threefolds}

Petrov \cite[Corollary 4.10]{Petrov} established
Akizuki--Nakano vanishing for smooth projective
globally $F$-split varieties in arbitrary positive
characteristic.
Extending this result to reflexive differential forms
on singular varieties is of particular importance
for applications.
Even in characteristic zero, Akizuki--Nakano vanishing
for reflexive differential forms can fail in dimension
four, even for varieties with only isolated Gorenstein
terminal singularities
\cite[Example 4.6 and Proposition 4.8]{GKP14}.
On the other hand, the negative-twist version of
Akizuki--Nakano vanishing holds for Cohen--Macaulay
log canonical threefolds by
\cite[Proposition 4.3]{GKP14} and
\cite[Corollary 6.6]{KSS10}.

In \cite[Theorem 1.2 (1)]{Sato-Takagi},
Akizuki--Nakano vanishing was established for globally
$F$-regular threefolds under the additional assumptions
that $X$ has only isolated singularities and that
the ample line bundle $L$ is globally generated and
defines a morphism that is generically \'etale onto
its image.

Applying Theorems~\ref{Introthm:d-1} and
\ref{Introthm:SFR}, we can remove all these additional
assumptions and establish Akizuki--Nakano vanishing
for arbitrary globally $F$-regular threefolds.
In fact, global $F$-regularity can be further weakened
to global $F$-splitting together with $F$-rationality
in codimension two and Cohen--Macaulayness.

\begin{theo}[Theorems~\ref{thm:BSV} and \ref{thm:ANV}]
\label{Introthm:ANV}
Let $X$ be a normal projective variety of dimension
$d\geq 2$ over a perfect field of characteristic $p>0$,
and let $L$ be an ample invertible sheaf on $X$.
\begin{enumerate}
    \item If $X$ is globally $F$-split, then
    \[
    H^0(X,\Omega_X^{[d-1]}\otimes L^{-1})=0.
    \]
    \item If $X$ is globally $F$-regular, then
    \[
    H^0(X,\Omega_X^{[i]}\otimes L^{-1})=0
    \]
    for $i\in\{1,d-1\}$.
    \item If $d=3$ and $X$ is Cohen--Macaulay,
    globally $F$-split, and $F$-rational in
    codimension two, then
    \[
    H^j(X,\Omega_X^{[i]}\otimes L^{-1})=0
    \]
    for all $i,j\geq 0$ satisfying $i+j<3$.
\end{enumerate}
\end{theo}

The key ingredient is the vanishing of global sections
of negatively twisted reflexive $(d-1)$-forms in (1).
In characteristic zero, a standard approach is to take
a resolution of singularities and reduce the problem
to the smooth case.
However, this approach is less effective in positive
characteristic, since global $F$-splitting is not in
general preserved under passage to a resolution.
Instead, we consider the contraction of the zero
section of the total space of $L^{-1}$ to the vertex
of the affine cone associated with $L$.
Since the conormal bundle of the zero section is $L$,
we can deduce the desired vanishing from the
logarithmic extension theorems established in
Theorems~\ref{Introthm:d-1} and \ref{Introthm:SFR}.

As a consequence of Theorem~\ref{Introthm:ANV} (3),
we deduce that globally $F$-split Fano threefolds
with only isolated complete intersection singularities
have unobstructed deformations and, in particular,
admit liftings to the ring of Witt vectors.

\begin{COR}[Corollary~\ref{cor:unobstructedness}]
Let $X$ be a normal globally $F$-split Fano threefold
over a perfect field $k$ of characteristic $p>0$
with only isolated complete intersection singularities.
Then the deformations of $X$ are unobstructed and
$X$ lifts to the ring $W(k)$ of Witt vectors.
\end{COR}

\subsubsection{Lipman--Zariski-type theorem}

The method used in the proof of
Theorem~\ref{Introthm:d-1} can be extended to show
that, when the logarithmic tangent sheaf is free,
the split surjectivity of the top-degree reflexive
Cartier operator descends to all lower degrees.

Combined with the criterion for Frobenius liftability
established in \cite{Kawakami-Takamatsu}, this gives
the following result.

\begin{theo}[Theorem~\ref{thm:Lipman-Zariski}]
\label{Introthm:Lipman-Zariski}
Let $X$ be a normal variety of dimension $d$ and let
$D$ be a reduced divisor on $X$.
Suppose that $(X,D)$ is globally $F$-split and that
$\T_X(-\log D)$ is free.
Then the reflexive Cartier operator
\[
Z\Omega_X^{[i]}(\log D)
\xlongrightarrow{C}
\Omega_X^{[i]}(\log D)
\]
is split surjective for every $0\leq i\leq d$.
In particular, $(X,D)$ is Frobenius liftable.
\end{theo}

In particular, if $(X,D)$ is $F$-pure and
$\T_X(-\log D)$ is locally free, then $(X,D)$ is
locally Frobenius liftable.

We now explain why we refer to this result as a
Lipman--Zariski-type theorem.

The classical Lipman--Zariski conjecture asserts that
a normal variety over a field of characteristic zero
with locally free tangent sheaf is smooth.
The conjecture is known to hold for log canonical
varieties \cite{Druel}, although a counterexample in
the general case has recently been announced
\cite{OpenAI-LZ}.

In positive characteristic, counterexamples to the
original conjecture have long been known, even among
$F$-pure varieties.
Indeed, there exist singular $F$-pure varieties with
locally free tangent sheaf, including certain toric
singularities and certain affine cones over ordinary
elliptic curves
\cite{Lipman65,Graf(LZ-conjecture)}.
However, by Theorem~\ref{Introthm:Lipman-Zariski},
these examples are locally Frobenius liftable.

Thus, Theorem~\ref{Introthm:Lipman-Zariski} can be
viewed as a positive characteristic analogue of the
Lipman--Zariski theorem for log canonical varieties,
with smoothness replaced by local Frobenius liftability.

To illustrate how restrictive Frobenius liftability is,
we recall that, among normal isolated complete
intersection singularities of dimension at least three
over an algebraically closed field of positive
characteristic, the only nonregular ones that are
Frobenius liftable are three-dimensional ordinary
double points \cite{Kawakami-Takamatsu3}
(cf.~\cite{Kawakami-Witaszek}).

\subsection{Strategies of the main proofs}
\label{Section:Strategy of Proof}

\subsubsection{Strategy of the proofs of
Theorems~\ref{Introthm:d-1} and
\ref{Introthm:Lipman-Zariski}}

Let $X$ be a normal variety of dimension $d$ over
a perfect field of characteristic $p>0$, and let $D$
be a reduced divisor on $X$.
Let $j\colon U\longhookrightarrow X$ be the inclusion
of the snc locus of $(X,D)$.
Set
\[
Z\Omega_U^i(\log D)\coloneqq
\ker\bigl(
F_*d\colon F_*\Omega_U^i(\log D)
\longrightarrow F_*\Omega_U^{i+1}(\log D)
\bigr)
\]
and
\[
Z\Omega_X^{[i]}(\log D)
\coloneqq j_*Z\Omega_U^i(\log D).
\]
Pushing forward the Cartier operator
\[
Z\Omega_U^i(\log D)
\xlongrightarrow{C}
\Omega_U^i(\log D)
\]
by $j$, we obtain the $i$-th reflexive Cartier operator
\[
Z\Omega_X^{[i]}(\log D)
\xlongrightarrow{C}
\Omega_X^{[i]}(\log D).
\]
By Theorem~\ref{thm:Kaw4}, if the $i$-th reflexive
Cartier operator is surjective, then $(X,D)$ satisfies
logarithmic extension for $i$-forms.
We refer to Section~\ref{preliminaries:Cartier operator}
for details of the Cartier operator.

The key idea in the proof of Theorem~\ref{Introthm:d-1}
is to apply this criterion by extending to the
logarithmic setting a contraction operator compatible
with the Cartier operator, introduced by
Bezrukavnikov--Kaledin
\cite[Lemma 2.1]{Bezrukavnikov-Kaledin}.

For a logarithmic vector field $\delta$ on $U$, we set
\[
 T_\delta
 \coloneqq
 \iota_{\delta^p}-L_\delta^{p-1}\circ\iota_\delta,
\]
where $\delta^p$ denotes the $p$-fold composition of
$\delta$ and $L_\delta$ is the Lie derivative given
by Cartan's formula.
We prove that $T_\delta$ sends closed forms to closed
forms and that the following diagram commutes:
\[
\begin{tikzcd}
 Z\Omega_U^i(\log D)
 \arrow[d,"T_\delta"']
 \arrow[r,"C"]
 &
 \Omega_U^i(\log D)
 \arrow[d,"\iota_\delta"]
 \\
 Z\Omega_U^{i-1}(\log D)
 \arrow[r,"C"]
 &
 \Omega_U^{i-1}(\log D).
\end{tikzcd}
\]
Moreover, we prove that
\begin{equation}\label{eq:action on T}
 T_{a\delta}(\theta)=a^pT_\delta(\theta)
\end{equation}
for all local sections
$\theta\in Z\Omega_U^i(\log D)$ and $a\in\sO_U$,
where the multiplication on the right-hand side
is understood in the underlying sheaf of
differential forms.

Take $\alpha\in H^0(U,\Omega_U^{d-1}(\log D))$.
We construct a section
$\beta\in H^0(U,Z\Omega_U^{d-1}(\log D))$
such that $C(\beta)=\alpha$.
Suppose that $X$ is affine and $(X,D)$ is $F$-pure.
Then we can take a splitting
\[
s\colon \omega_U(D)\longrightarrow F_*\omega_U(D)
\]
of the top-degree Cartier operator.
Choose an open covering $\{U_i\}_i$ of $U$ such that
$\omega_{U_i}(D)=\eta_i\cdot\sO_{U_i}$.
Then the isomorphism
\[
\omega_{U_i}(D)\otimes\T_{U_i}(-\log D)
\xlongrightarrow{\ \sim\ }
\Omega_{U_i}^{d-1}(\log D),
\qquad
\eta_i\otimes\delta_i\longmapsto\iota_{\delta_i}(\eta_i)
\]
shows that there exists a unique logarithmic vector
field
\[
\delta_i\in H^0(U_i,\T_{U_i}(-\log D))
\]
such that
$\iota_{\delta_i}(\eta_i)=\alpha|_{U_i}$.
Set
\[
 \beta_i\coloneqq T_{\delta_i}(s(\eta_i)).
\]
By the compatibility of $T_{\delta_i}$ with the Cartier
operator, we have $C(\beta_i)=\alpha|_{U_i}$.
On an overlap $U_i\cap U_j$, replacing $\eta_i$ by
$u\eta_i$ for a unit $u$ replaces $\delta_i$ by
$u^{-1}\delta_i$ and $s(\eta_i)$ by $u^ps(\eta_i)$.
Thus, by \eqref{eq:action on T}, the local sections
$\beta_i$ agree on overlaps and glue to the desired
section $\beta$.

The special feature of degree $d-1$ is that the vector
field $\delta_i$ is uniquely determined once a generator
of the logarithmic canonical sheaf is fixed.
In lower degrees, the corresponding expressions as
sums of iterated contractions are generally nonunique,
and the same gluing argument no longer applies.
In fact, our counterexamples in
Theorem~\ref{Introthm:counterexample} show that, in
general, no such construction can yield lifts via the
Cartier operator of all lower-degree logarithmic forms.

On the other hand, if the logarithmic tangent sheaf
is free, we can choose a global basis and use iterated
Cartier contractions to construct lifts of the
corresponding basis elements of reflexive logarithmic
differential forms in every degree.
Extending these lifts $\sO_X$-linearly, we obtain
splittings of the reflexive Cartier operators.
This is the key idea behind the proof of
Theorem~\ref{Introthm:Lipman-Zariski}.

\subsubsection{Strategy of the proof of
Theorem~\ref{Introthm:SFR}}

Our goal is to establish the surjectivity of the
first reflexive Cartier operator on an $F$-rational
variety $X$ that is $F$-pure in codimension two.
Since $X$ is Cohen--Macaulay and $F$-injective,
the sheaf $B\Omega_X^{[1]}$ is Cohen--Macaulay.
Thus, as in \cite{Kawakami-Sato}, it suffices to
establish the surjectivity of the first reflexive
Cartier operator in codimension two.
We are therefore reduced to proving the following
statement.

\begin{PROP}\label{Introprop}
Let $(R,\m,\kappa)$ be a two-dimensional $F$-rational
and $F$-pure local domain essentially of finite type
over a perfect field $k$.
Then the first reflexive Cartier operator
\[
Z\Omega_{R/k}^{[1]}
\xlongrightarrow{C}
\Omega_{R/k}^{[1]}
\]
is surjective.
\end{PROP}

\begin{rem}
We emphasize that the above statement does not
follow from the corresponding result for surfaces,
such as Theorem~\ref{Introthm:surface}.
Although $R$ has Krull dimension two, its residue field
$\kappa$ need not be algebraic over $k$.
In particular, we have
\[
\operatorname{rank}_R\Omega_{R/k}^{[1]}
=
\operatorname{trdeg}_k\operatorname{Frac}(R)
=
2+\operatorname{trdeg}_k\kappa,
\]
which can be arbitrarily large.
Thus, two-forms are no longer necessarily top-degree
forms, and the arguments specific to surfaces do not
directly apply to this setting.
\end{rem}

The main idea of the proof of Proposition~\ref{Introprop}
is to descend the surjectivity of the reflexive Cartier
operator from higher-degree forms, established in
Theorem~\ref{Introthm:d-1}, to one-forms by means of
purely inseparable covers.

The proof consists of three main ingredients:
the construction of derivations via purely inseparable
covers, the descent of the surjectivity of reflexive
Cartier operators on these covers, and the recovery
of surjectivity on the original variety by varying
the covers.

\medskip
\noindent
\textit{Construction of derivations via purely
inseparable covers.}
Set $r=\operatorname{trdeg}_k\kappa$ and
$d=\operatorname{trdeg}_k\operatorname{Frac}(R)=r+2$.
Choose lifts $t_1,\ldots,t_r\in R$ of a separating
transcendence basis of $\kappa/k$, and set
$K\coloneqq k(t_1,\ldots,t_r)\subseteq R$.
Although the derivations $\partial/\partial t_i$
are defined on $K$, they need not extend to
derivations on $R$.
To overcome this difficulty, we consider the purely
inseparable cover defined by
\[
 S\coloneqq R\otimes_K K^{1/p}
 \simeq
 R[s_1,\ldots,s_r]/
 (s_1^p-t_1,\ldots,s_r^p-t_r).
\]
As we show in Section~\ref{section:SFR},
$(S,\m S)$ is a two-dimensional local domain
that is both $F$-pure and $F$-rational.
Since we are in characteristic $p>0$, we have
\[
 \Omega_{S/R}^1=\bigoplus_{i=1}^r S\,ds_i.
\]
Note that, in contrast, the relative differentials
would vanish if we took a cover induced by a finite
separable extension of $K$.

In this way, we obtain $R$-derivations
\[
 D_i\coloneqq\frac{\partial}{\partial s_i}
 \colon S\longrightarrow S
\]
satisfying $D_i(s_j)=\delta_{ij}$.

The advantage of taking this purely inseparable
cover is that it provides $r$ $S$-linearly independent
$R$-derivations without increasing the dimension.
For instance, if we simply took the polynomial ring
$R[s_1,\ldots,s_r]$, its dimension would be larger
by $r$, and hence this construction would not serve
our purpose.

\medskip
\noindent
\textit{Descent of the surjectivity of reflexive
Cartier operators.}
Let $U$ and $U_S$ be the punctured spectra of $R$
and $S$, respectively, and let $\pi\colon U_S\to U$
be the induced morphism.
Since each $D_i$ is an $R$-derivation, we have
\[
 \iota_{D_i}(\pi^*\alpha)=0
\]
for every $\alpha\in H^0(U,\Omega_{U/k}^1)$.
Consequently,
\[
 \iota_{D_r}\cdots\iota_{D_1}
 \bigl(ds_1\wedge\cdots\wedge ds_r
       \wedge\pi^*\alpha\bigr)
 =\pi^*\alpha.
\]
Since $r+1=d-1$, it follows from
Theorem~\ref{Introthm:d-1}, applied after localization,
that there exists
\[
 \theta\in H^0(U_S,Z\Omega_{U_S/k}^{d-1})
\]
such that
\[
 C(\theta)
 =ds_1\wedge\cdots\wedge ds_r\wedge\pi^*\alpha.
\]
By repeatedly applying the compatibility of
Cartier contractions with the Cartier operator,
we obtain
\[
 C(T_{D_r}\cdots T_{D_1}(\theta))
 =
 \iota_{D_r}\cdots\iota_{D_1}(C(\theta))
 =
 \pi^*\alpha.
\]
Therefore, $\pi^*\alpha$ admits a lift via the
first reflexive Cartier operator on $S$.

\medskip
\noindent
\textit{Deforming the covers and purely inseparable
descent.}
The difficulty is that the existence of a lift via
the reflexive Cartier operator after a purely
inseparable pullback does not necessarily imply
the existence of a lift on the original variety.
Indeed, purely inseparable pullbacks may lose
information about differential forms.

To recover this information, we vary the purely
inseparable covers by deforming the lifts
$t_1,\ldots,t_r$ of the separating transcendence
basis.

Although we do not explain the details of the descent
argument here, we emphasize that $F$-rationality plays
a crucial role in this purely inseparable descent.
The $F$-rationality and $F$-purity of $S$ yield,
by Lemma~\ref{lem:socle}, the surjectivity of the
restricted Frobenius trace map
\[
 \Tr_F\colon F_*(\m S\cdot\omega_S)
 \longrightarrow\omega_S.
\]
By Matlis duality, this is equivalent to the image
of Frobenius on $H^2_{\m S}(S)$ having trivial
intersection with its socle.
This property plays a crucial role in controlling
the Cartier obstructions as the purely inseparable
covers vary.
In general, even when $\omega_S$ is invertible,
this surjectivity does not follow from $F$-purity
alone.
This is the only point in the proof of
Proposition~\ref{Introprop} where $F$-rationality
is used in an essential way.

Although a single purely inseparable cover may lose
information about Cartier obstructions, deforming
the covers allows us to recover enough information
to establish the surjectivity of the reflexive
Cartier operator on the original variety.

\medskip
\noindent
\textbf{Use of AI.}\enspace
OpenAI's ChatGPT (GPT-6.2) was used in the preparation
of this paper.
The overall research direction, the formulation of
the main theorems, and the general strategies for
their proofs were determined by the author.
ChatGPT was used extensively to suggest and develop
detailed mathematical arguments, including intermediate
results, proofs, and counterexamples.
It was also used to refine the wording and improve
the clarity of the exposition.
The author independently verified all mathematical
statements and proofs and takes full responsibility
for the content of this paper.

\medskip
\noindent
\textbf{Acknowledgements.}\enspace
This work was supported by JSPS KAKENHI Grant Number
JP24K16897 and the Inamori Foundation.

\section{Preliminaries}\label{section:Preliminaries}

\subsection{Conventions}
A variety is an integral separated scheme of finite type over the
fixed perfect field $k$ of characteristic $p>0$.
We denote by $F$ the absolute Frobenius morphism.

For a coherent $\sO_X$-module $\mathcal{F}$, we write
$\mathcal{F}^*\coloneqq
\mathcal{H}om_{\sO_X}(\mathcal{F},\sO_X)$.

For a $\Q$-divisor $A$ on a normal variety $X$, the notation
$\sO_X(A)$ means $\sO_X(\lfloor A\rfloor)$.
For a reflexive sheaf $\mathcal{F}$ on $X$, we write
\[
\mathcal{F}(A)
\coloneqq
(\mathcal{F}\otimes\sO_X(A))^{**}.
\]

For a reduced divisor $D$ on a normal variety $X$, let
$j\colon U\longhookrightarrow X$ be the inclusion of the
snc locus of $(X,D)$. We set
\[
\Omega_X^{[i]}(\log D)\coloneqq
j_*\Omega_U^i(\log D|_U),\qquad
\T_X(-\log D)\coloneqq
\Omega_X^{[1]}(\log D)^*.
\]
These are reflexive $\sO_X$-modules, and
$\Omega_X^{[d]}(\log D)=\omega_X(D)$, where $d=\dim X$.
We set $\Omega_X^i(\log D)=0$ for $i<0$ and
$\Omega_X^{[i]}(\log D)=0$ for $i<0$ or $i>\dim X$.
In particular,
$\Omega_X^{[0]}(\log D)=\sO_X$.

When $D=0$, we omit $\log D$ from the notation.
For an open subset $U\subseteq X$, we often write $D$
for the restriction $D|_U$ when no confusion is likely.

\subsection{\texorpdfstring{$F$}{F}-singularities}

We recall the definitions and basic properties of the four
classes of $F$-singularities considered in this paper.
We refer to \cite{Takagi-Watanabe} for a general introduction
to the theory of $F$-singularities.

\begin{defn}\label{def:F-sing}
Let $X$ be a normal variety and let $D$ be a reduced
divisor on $X$.
\begin{enumerate}
\item
We say that $(X,D)$ is \emph{globally $F$-split} if
the natural map
\begin{equation}\label{eq:Frobenius}
\sO_X\xlongrightarrow{F} F_*\sO_X\longhookrightarrow F_*\sO_X((p-1)D)
\end{equation}
splits as an $\sO_X$-module homomorphism.
We say that $(X,D)$ is \emph{$F$-pure} if
\eqref{eq:Frobenius} splits locally.
When $D=0$, we simply say that $X$ is globally
$F$-split or $F$-pure, respectively.

\item
We say that $X$ is \emph{globally $F$-regular} if,
for every effective Cartier divisor $E$ on $X$,
there exists an integer $e>0$ such that the natural map
\begin{equation}\label{eq:extend Frobenius}
\sO_X\xlongrightarrow{F^e} F^e_*\sO_X
\longhookrightarrow F^e_*\sO_X(E)
\end{equation}
splits as an $\sO_X$-module homomorphism.
We say that $X$ is \emph{strongly $F$-regular} if
$X$ admits an affine open covering consisting of
globally $F$-regular varieties.

\item
We say that $X$ is \emph{$F$-injective} if, for every
closed point $x\in X$ and every $i\geq 0$, the Frobenius map
\[
H^i_{\m_x}(\sO_{X,x})
\xlongrightarrow{F}
H^i_{\m_x}(F_*\sO_{X,x})
\]
is injective.

\item
We say that $X$ is \emph{$F$-rational} if $X$ is
Cohen--Macaulay and, for every closed point $x\in X$
and every $0\neq c\in\sO_{X,x}$, the composite map
\[
H^d_{\m_x}(\sO_{X,x})
\xlongrightarrow{F^e}
H^d_{\m_x}(F^e_*\sO_{X,x})
\xlongrightarrow{F^e_*(\times c)}
H^d_{\m_x}(F^e_*\sO_{X,x})
\]
is injective for every sufficiently large integer $e$,
where $d=\dim X$.
\end{enumerate}
\end{defn}

Throughout this paper, we frequently make use of the
following dual characterizations of $F$-singularities.

\begin{prop}\label{prop:dual of F-sing}
Let $X$ be a normal variety and let $D$ be a reduced
divisor on $X$.
\begin{enumerate}
\item
The pair $(X,D)$ is globally $F$-split if and only if
the Frobenius trace map
\begin{equation}\label{eq:Frobenius trace}
F_*\omega_X(D)\xlongrightarrow{\Tr_F}\omega_X(D)
\end{equation}
is split surjective.
The pair $(X,D)$ is $F$-pure if and only if
\eqref{eq:Frobenius trace} is locally split surjective.

\item
The variety $X$ is globally $F$-regular if and only if,
for every effective Cartier divisor $E$ on $X$,
there exists an integer $e>0$ such that the composite map
\begin{equation}\label{eq:restricted Frobenius trace}
F_*^e(\omega_X(-E))
\longhookrightarrow F^e_*\omega_X
\xlongrightarrow{\Tr_{F^e}}\omega_X
\end{equation}
is split surjective.
The variety $X$ is strongly $F$-regular if and only if
it admits an affine open covering on each member of
which the above condition holds.

\item
If $X$ is $F$-injective, then the Frobenius trace map
\[
\Tr_F\colon F_*\omega_X\longrightarrow\omega_X
\]
is surjective.
The converse also holds if $X$ is Cohen--Macaulay.

\item
The variety $X$ is $F$-rational if and only if $X$ is
Cohen--Macaulay and, for every closed point $x\in X$
and every $0\neq c\in\sO_{X,x}$, the composite map
\[
F_*^e(c\cdot\omega_{X,x})
\longhookrightarrow F^e_*\omega_{X,x}
\xlongrightarrow{\Tr_{F^e}}\omega_{X,x}
\]
is surjective for every sufficiently large integer $e$.
\end{enumerate}
\end{prop}

\begin{proof}
Let $U$ be the snc locus of $(X,D)$.
By finite duality and the projection formula,
applying $\sHom_{\sO_U}(-,\omega_U(D|_U))$
to \eqref{eq:Frobenius} restricted to $U$ yields
\eqref{eq:Frobenius trace} restricted to $U$.
Since all the sheaves involved are reflexive,
assertion (1) follows.

Similarly, assertion (2) follows by applying
$\sHom_{\sO_X}(-,\omega_X)$ to
\eqref{eq:extend Frobenius}.

By local duality, the Frobenius trace map on the
canonical module is surjective if and only if
the Frobenius map on the top local cohomology module
is injective. This proves assertion (3).

Similarly, by local duality, the injectivity of
the composite map in Definition~\ref{def:F-sing}~(4)
in degree $d$ is equivalent to the surjectivity
of the composite map
\[
F_*^e\omega_{X,x}
\xlongrightarrow{F_*^e(\times c)}
F_*^e\omega_{X,x}
\xlongrightarrow{\Tr_{F^e}}
\omega_{X,x}.
\]
Since $\omega_{X,x}$ is torsion-free, this is equivalent
to the surjectivity of the restricted Frobenius trace
\[
F_*^e(c\omega_{X,x})
\longrightarrow \omega_{X,x}.
\]
Thus, assertion (4) follows.
\end{proof}

Via reduction modulo $p$, strongly $F$-regular,
$F$-rational, $F$-pure, and $F$-injective singularities
are regarded as positive characteristic counterparts of
klt, rational, log canonical, and Du Bois singularities,
respectively.
More precisely, a normal $\mathbb{Q}$-Gorenstein variety
in characteristic zero is klt if and only if it is of
strongly $F$-regular type, and a variety has rational
singularities if and only if it is of $F$-rational type.
Moreover, normal $\mathbb{Q}$-Gorenstein varieties of
dense $F$-pure type have log canonical singularities,
and varieties of dense $F$-injective type have Du Bois
singularities.
The converses of the latter two statements hold under
the weak ordinarity conjecture
(see \cite[Proposition 4.10]{Takagi-Watanabe}).

The implications among these classes of singularities
are summarized in the following diagrams.
\[
\begin{array}{c}
\textbf{Characteristic zero}\\[6pt]
\begin{tikzcd}[column sep=large, row sep=large]
\text{klt} \arrow[r, Rightarrow] \arrow[d, Rightarrow]
& \text{rational} \arrow[d, Rightarrow]\\
\text{lc} \arrow[r, Rightarrow]
& \text{Du Bois}
\end{tikzcd}
\end{array}
\qquad
\begin{array}{c}
\textbf{Positive characteristic}\\[6pt]
\begin{tikzcd}[column sep=large, row sep=large]
\text{strongly $F$-regular}
\arrow[r, Rightarrow] \arrow[d, Rightarrow]
& \text{$F$-rational} \arrow[d, Rightarrow]\\
\text{$F$-pure} \arrow[r, Rightarrow]
& \text{$F$-injective}
\end{tikzcd}
\end{array}
\]

We refer to \cite{Takagi-Watanabe} for details.

\subsection{Reflexive Cartier operator}
\label{preliminaries:Cartier operator}

In this subsection, we review the reflexive Cartier operator,
which is our main tool for establishing logarithmic extension.

On an snc pair $(U,D_U)$, we define locally free
$\sO_U$-modules as follows:
\[
\begin{split}
B\Omega_U^i(\log D_U)&\coloneqq
\im\bigl(F_*d\colon F_*\Omega_U^{i-1}(\log D_U)
\longrightarrow F_*\Omega_U^i(\log D_U)\bigr),\\
Z\Omega_U^i(\log D_U)&\coloneqq
\ker\bigl(F_*d\colon F_*\Omega_U^i(\log D_U)
\longrightarrow F_*\Omega_U^{i+1}(\log D_U)\bigr).
\end{split}
\]
By definition, we have a short exact sequence
\begin{equation}\label{eq:ZOmegaB}
0\longrightarrow Z\Omega_U^i(\log D_U)
\longrightarrow F_*\Omega_U^i(\log D_U)
\xlongrightarrow{F_*d} B\Omega_U^{i+1}(\log D_U)
\longrightarrow 0.
\end{equation}
Moreover, the Cartier isomorphism yields a short exact
sequence
\begin{equation}\label{eq:BZOmega}
0\longrightarrow B\Omega_U^i(\log D_U)
\longrightarrow Z\Omega_U^i(\log D_U)
\xlongrightarrow{C} \Omega_U^i(\log D_U)
\longrightarrow 0.
\end{equation}
Recall that $C(f^{p-1}df)=df$,
$C(d\log t)=d\log t$, and $C(a^p\alpha)=aC(\alpha)$.
Moreover, the Cartier operator is compatible with
wedge products of closed differential forms, that is,
\[
C(\alpha\wedge\beta)=C(\alpha)\wedge C(\beta).
\]

For a normal pair $(X,D)$ with reduced boundary, let
$j\colon U\longhookrightarrow X$ be the inclusion of the snc
locus and put
\[
B\Omega_X^{[i]}(\log D)\coloneqq
j_*B\Omega_U^i(\log D|_U),\qquad
Z\Omega_X^{[i]}(\log D)\coloneqq
j_*Z\Omega_U^i(\log D|_U).
\]
These are reflexive sheaves.
By pushing forward $C$, we define the reflexive Cartier
operator
\[
Z\Omega_X^{[i]}(\log D)
\xlongrightarrow{C} \Omega_X^{[i]}(\log D).
\]
Then the following equalities hold:
\begin{align*}
Z\Omega_X^{[i]}(\log D)
&=\ker\bigl(F_*d\colon F_*\Omega_X^{[i]}(\log D)
\longrightarrow F_*\Omega_X^{[i+1]}(\log D)\bigr),\\
B\Omega_X^{[i]}(\log D)
&=\ker\bigl(C\colon Z\Omega_X^{[i]}(\log D)
\longrightarrow \Omega_X^{[i]}(\log D)\bigr).
\end{align*}
By pushing forward \eqref{eq:ZOmegaB}, we obtain an
exact sequence
\[
0\longrightarrow Z\Omega_X^{[i]}(\log D)
\longrightarrow F_*\Omega_X^{[i]}(\log D)
\xlongrightarrow{F_*d} B\Omega_X^{[i+1]}(\log D).
\]
Taking $i=0$, we obtain the Frobenius exact sequence
\begin{equation}\label{eq:OOB}
0\longrightarrow \sO_X
\xlongrightarrow{F} F_*\sO_X
\longrightarrow B\Omega_X^{[1]}.
\end{equation}
Note that $B\Omega_X^{[1]}=B\Omega_X^{[1]}(\log D)$,
since the image of the differential from degree zero
is independent of the boundary.
If $X$ is globally $F$-split (resp.~$F$-pure), then
\eqref{eq:OOB} is surjective on the right and is
split exact (resp.~locally split exact).

By pushing forward \eqref{eq:BZOmega}, we obtain an
exact sequence
\[
0\longrightarrow B\Omega_X^{[i]}(\log D)
\longrightarrow Z\Omega_X^{[i]}(\log D)
\xlongrightarrow{C} \Omega_X^{[i]}(\log D).
\]
Taking $i=d\coloneqq\dim X$, we obtain the exact sequence
\begin{equation}\label{eq:Bomegaomega}
0\longrightarrow B\Omega_X^{[d]}(\log D)
\longrightarrow F_*\omega_X(D)
\xlongrightarrow{\Tr_F} \omega_X(D).
\end{equation}
In particular, the top-degree reflexive Cartier operator
coincides with the Frobenius trace map.
If $(X,D)$ is globally $F$-split (resp.~$F$-pure), then
\eqref{eq:Bomegaomega} is split exact
(resp.~locally split exact).
If $X$ is $F$-injective, then $\Tr_F$ is surjective
in the case $D=0$.

Recall that $(X,D)$ is said to be
\emph{Frobenius liftable} if there exists a flat lifting
of $X$ to $W_2(k)$, together with a lifting of the
Frobenius morphism and compatible flat liftings
of the irreducible components of $D$
(see \cite[Definition 2.2]{Kawakami-Takamatsu}
for details).
We say that $(X,D)$ is \emph{locally Frobenius liftable}
if there exists an affine open covering $\{U_i\}_i$
of $X$ such that $(U_i,D|_{U_i})$ is Frobenius liftable
for every $i$.
We use the following characterization of Frobenius
liftability in terms of the reflexive Cartier operator.
Although the base field is assumed to be algebraically
closed in \cite{Kawakami-Takamatsu}, the proof of
\cite[Theorem 3.3]{Kawakami-Takamatsu}
works over any perfect field.

\begin{thm}[{\cite[Theorem 3.3]{Kawakami-Takamatsu}}]
\label{thm:F-liftable criterion}
Let $X$ be a normal variety of dimension $d$ and let
$D$ be a reduced divisor on $X$.
Then the following are equivalent:
\begin{enumerate}
    \item $(X,D)$ is Frobenius liftable.
    \item The first reflexive Cartier operator
    $Z\Omega_X^{[1]}(\log D)\xlongrightarrow{C}
    \Omega_X^{[1]}(\log D)$ is split surjective.
    \item For every $0\leq i\leq d$, the $i$-th reflexive
    Cartier operator
    $Z\Omega_X^{[i]}(\log D)\xlongrightarrow{C}
    \Omega_X^{[i]}(\log D)$ is split surjective.
\end{enumerate}
\end{thm}

\subsection{Extension for differential forms}

In this subsection, we review known results on logarithmic
extension for $F$-singularities.

Since the top-degree reflexive Cartier operator coincides
with the Frobenius trace map,
Proposition~\ref{prop:dual of F-sing}~(1), (3) and
Theorem~\ref{thm:Kaw4} imply that logarithmic extension
for top-degree forms holds for $F$-pure pairs and
$F$-injective varieties.
In particular, it holds for strongly $F$-regular
and $F$-rational varieties.
Moreover, by Theorems~\ref{thm:F-liftable criterion}
and \ref{thm:Kaw4}, locally Frobenius liftable pairs
satisfy logarithmic extension in all degrees.

In dimension two, logarithmic extension is known to hold
for $F$-pure singularities.
The results of Hirokado \cite{Hirokado} on
rational double points and the techniques of
Graf \cite{Gra} play important roles in this setting.
For proofs valid in arbitrary characteristic and
allowing reduced boundaries, we refer to
\cite[Theorem A]{Kaw6} and
\cite[Theorem B]{Kawakami-Takamatsu}, based on
Steenbrink-type vanishing and Frobenius liftability,
respectively.

\begin{thm}[{\cite[Theorem A and Remark 3.6]{Kaw6},
\cite[Theorem B]{Kawakami-Takamatsu}}]
Let $X$ be a normal surface and let $D$ be a reduced
divisor on $X$ such that $(X,D)$ is $F$-pure.
Then $(X,D)$ satisfies logarithmic extension in all degrees.
\end{thm}

The previous proofs in arbitrary characteristic rely,
at some stage, on the classification of surface
singularities, including detailed results on
$F$-pure rational double points.
In contrast, the proof of Theorem~\ref{Introthm:d-1}
is based on descending the surjectivity of the
reflexive Cartier operator to lower degrees,
while in Theorem~\ref{Introthm:surface} we give a simple
proof under the weaker assumption of $F$-injectivity,
directly exploiting its definition.

For $F$-rational singularities whose singular locus has
codimension at least three, the surjectivity of the
first reflexive Cartier operator can be established
directly, using depth conditions rather than descending
from higher-degree Cartier operators
(see \cite[Lemma 3.10]{Kaw4}).
In particular, we have the following consequence of
\cite[Theorem D]{Kaw4}.

\begin{thm}[{\cite[Theorem D]{Kaw4}}]
\label{thm:F-rat isolated}
Let $X$ be an $F$-rational variety whose singular locus
has codimension at least three.
Then $X$ satisfies logarithmic extension for one-forms.
\end{thm}

We will see in Section~\ref{Section:Counterexamples}
that the codimension assumption in
Theorem~\ref{thm:F-rat isolated} is essential.
On the other hand, as we will see in
Corollary~\ref{cor:isolated}, logarithmic extension
for one-forms holds for isolated $F$-injective
singularities without any additional depth assumption.

In \cite{Kawakami-Sato}, the codimension assumption
on the singular locus in
Theorem~\ref{thm:F-rat isolated} was removed under
the stronger assumption of strong $F$-regularity.

\begin{thm}[{\cite[Theorem A]{Kawakami-Sato}}]
\label{thm:SFR for one forms}
Let $X$ be a strongly $F$-regular variety.
Then $X$ satisfies logarithmic extension for one-forms.
\end{thm}

This proof also proceeds by directly establishing the
surjectivity of the first reflexive Cartier operator,
rather than descending the surjectivity from
higher-degree Cartier operators.
To this end, it relies on the classification of
two-dimensional strongly $F$-regular local rings
with possibly imperfect residue fields and on
birational geometric arguments based on the minimal
model program, following Graf's approach
\cite{Gra} to logarithmic extension.

In contrast, in Section~\ref{section:SFR}, we establish
logarithmic extension for one-forms under the weaker
assumptions that $X$ is $F$-rational and $F$-pure
in codimension two, by descending the surjectivity
of the reflexive Cartier operator.
Our proof exploits techniques specific to positive
characteristic, using purely inseparable covers
instead of the classification of surface singularities
and the minimal model program.

\section{Cartier contraction and Frobenius splitting}\label{section:Cartier contraction}

In this section, we develop the theory of contraction
operators compatible with the Cartier operator, introduced
by Bezrukavnikov--Kaledin
\cite{Bezrukavnikov-Kaledin}, which we call Cartier
contractions, and establish logarithmic extension for
$(d-1)$-forms on $d$-dimensional $F$-pure pairs.
The key point is to establish identities for Cartier
contractions at the level of differential forms
themselves, rather than merely at the level of the
cohomology sheaves
\[
 \sH^i(F_*\Omega_X^\bullet(\log D))
 =Z\Omega_X^i(\log D)/B\Omega_X^i(\log D).
\]
We also extend their construction to the logarithmic
setting and give proofs valid in arbitrary positive
characteristic, including characteristic two.

\subsection{The Cartier contraction}
In this subsection, $(X,D)$ is an snc pair of dimension $d$. We often omit $F_*$
from formulas for additive operators on differential forms.

For a local section $\delta$ of $\T_X(-\log D)$,
the \emph{contraction} $\iota_\delta$ is the
antiderivation of degree $-1$ determined by
\[
\iota_\delta(f)=0,\qquad \iota_\delta(df)=\delta(f),\qquad
\iota_\delta(d\log t)=\delta(t)/t.
\]
Since $\delta$ is logarithmic, we have $\delta(t)\in(t)$
whenever $t$ is a local defining equation of a
component of $D$. Thus $\delta(t)/t$ is a regular
function.
Thus contraction preserves
logarithmic forms. It satisfies $\iota_\delta^2=0$ and
\[
\iota_\delta(\alpha\wedge\beta)=
\iota_\delta\alpha\wedge\beta+(-1)^r\alpha\wedge\iota_\delta\beta
\quad(\deg\alpha=r).
\]
For $\xi=\delta_1\wedge\cdots\wedge\delta_r$ we use the convention
$\iota_\xi=\iota_{\delta_r}\circ \cdots\circ \iota_{\delta_1}$. The perfect
exterior pairing gives
\begin{equation}\label{eq:top-contraction}
\omega_X(D)\otimes\bigwedge^r\T_X(-\log D)
 \xlongrightarrow{\ \simeq\ }\Omega_X^{d-r}(\log D),
\qquad \eta\otimes\xi\longmapsto\iota_\xi\eta.
\end{equation}

Define the \emph{Lie derivative} $L_\delta\coloneqq d\iota_\delta+\iota_\delta d$. It is a derivation
of degree zero, commutes with $d$ and $\iota_\delta$, and satisfies
\begin{equation}\label{eq:lie-rules}
\begin{split}
L_\delta^n(\alpha\wedge\beta)
 &=\sum_{j=0}^n\binom nj L_\delta^j\alpha\wedge L_\delta^{n-j}\beta,\\
L_\delta^p&=L_{\delta^p}.
\end{split}
\end{equation}
The first identity follows by induction from the derivation rule.
For the second, both sides are derivations, since the intermediate
binomial coefficients vanish in characteristic $p$. They agree on
functions and on their differentials. This proves equality on
ordinary forms and hence, by restriction to the generic point, on
logarithmic forms.

Following \cite[Lemma 2.1]{Bezrukavnikov-Kaledin}, we consider the following operator in the logarithmic setting.
Recall that the $\sO_X$-module structure on $F_*M$ is given by
$a\cdot m=a^pm$. 

\begin{defn}\label{def:T}
The \emph{Cartier contraction} $T_\delta$ associated to $\delta$ is an $\sO_X$-module homomorphism defined by
\[
T_\delta\coloneqq \iota_{\delta^p}-L_\delta^{p-1}\iota_\delta
\colon F_*\Omega_X^i(\log D)\longrightarrow
F_*\Omega_X^{i-1}(\log D).
\]
Note that $T_\delta$ is not additive in $\delta$
in general.
\end{defn}

\begin{lem}[Hochschild's formula and its module version]
\label{lem:hochschild}
Let $R$ be a commutative ring of characteristic $p>0$, let $\delta$ be a derivation of $R$, and let $a\in R$. Put $b=(a\delta)^{p-1}(a)$.
Then
\begin{equation}\label{eq:hoch}
(a\delta)^p=a^p\delta^p+b\delta.
\end{equation}
If $M$ is an $R$-module with an additive operator $L$ satisfying
$L(fm)=\delta(f)m+fL(m)$, then
\begin{equation}\label{eq:module}
(aL)^{p-1}(am)=a^pL^{p-1}(m)+bm.
\end{equation}
\end{lem}
\begin{proof}
We first prove \eqref{eq:hoch}. By repeated application of the
Leibniz rule, we can expand
\[
(a\delta)^p
=
a^p\delta^p+\sum_{j=1}^{p-1}c_j\delta^j,
\]
where each $c_j$ is a universal polynomial, with integer
coefficients reduced modulo $p$, in
$a,\delta(a),\delta^2(a),\ldots$.
The coefficient of $\delta^p$ is $a^p$, and the coefficient of $\delta$ is
\[
c_1=(a\delta)^{p-1}(a)=b.
\]

It remains to show that $c_j=0$ for $2\leq j\leq p-1$.
To justify comparison of coefficients, work in the polynomial ring
\[
S=\mathbb F_p[a_0,a_1,\ldots,u_0,u_1,\ldots,v_0,v_1,\ldots]
\]
with derivation
\[
\delta(a_i)=a_{i+1},\qquad
\delta(u_i)=u_{i+1},\qquad
\delta(v_i)=v_{i+1},
\]
and set $a=a_0$. The coefficients $c_j$ then belong to
$\mathbb F_p[a_0,a_1,\ldots]$.

Recall that the $p$-th iterate of any derivation in
characteristic $p$ is again a derivation.
Consequently, both $(a_0\delta)^p$ and $a_0^p\delta^p$
are derivations, and so is their difference
\[
E=(a_0\delta)^p-a_0^p\delta^p
  =\sum_{j=1}^{p-1}c_j\delta^j.
\]
Applying the derivation rule for $E$ to $u_0v_0$ gives
\[
0=E(u_0v_0)-E(u_0)v_0-u_0E(v_0)
 =
\sum_{j=2}^{p-1}c_j
\sum_{\ell=1}^{j-1}
\binom j\ell u_\ell v_{j-\ell}.
\]
For each $2\leq j\leq p-1$, the coefficient of
$u_1v_{j-1}$ is $jc_j$.
Since the variables are algebraically independent and $j$
is invertible in $\mathbb F_p$, we obtain $c_j=0$.
Specializing $a_i$ to $\delta^i(a)$, we have
\[
(a\delta)^p=a^p\delta^p+b\delta
\]
over any commutative ring of characteristic $p$.

We now deduce the module identity \eqref{eq:module}.
Fix $m\in M$, and extend $\delta$ to a derivation
$\widetilde\delta$ of
\[
R[z_0,z_1,z_2,\ldots]
\]
by setting $\widetilde\delta(z_j)=z_{j+1}$.
Applying \eqref{eq:hoch} to $z_0$ gives
\[
(a\widetilde\delta)^p(z_0)
=
a^p\widetilde\delta^p(z_0)
+b\widetilde\delta(z_0)
=
a^pz_p+bz_1.
\]
Since $(a\widetilde\delta)(z_0)=az_1$, this can be rewritten as
\begin{equation}\label{eq:Hochschild}
    (a\widetilde\delta)^{p-1}(az_1)=a^pz_p+bz_1.
\end{equation}

Consider the free $R$-submodule
\[
N=\bigoplus_{j\geq1}Rz_j
\]
of this polynomial ring. It is preserved by
$\widetilde\delta$.
Define an $R$-linear map
\[
\Phi\colon N\longrightarrow M,
\qquad
\Phi(z_j)=L^{j-1}(m).
\]
The Leibniz rule of $L$ implies that
$\Phi\widetilde\delta=L\Phi$. Explicitly, for $r\in R$,
\[
\begin{aligned}
\Phi\bigl(\widetilde\delta(rz_j)\bigr)
&=\Phi\bigl(\delta(r)z_j+rz_{j+1}\bigr)\\
&=\delta(r)L^{j-1}(m)+rL^j(m)\\
&=L\bigl(rL^{j-1}(m)\bigr)
=L\bigl(\Phi(rz_j)\bigr).
\end{aligned}
\]
Since $\Phi$ is $R$-linear, it also intertwines
$a\widetilde\delta$ and $aL$.
Applying $\Phi$ to \eqref{eq:Hochschild} therefore yields
\[
(aL)^{p-1}(am)=a^pL^{p-1}(m)+bm,
\]
as required.
\end{proof}

The following proposition is the key technical result
of this section.
It is crucial here that we consider $T_{\delta}$ at the level
of $\Omega^{i}_X(\log D)$ rather than $Z\Omega^{i}_X(\log D)/B\Omega^{i}_X(\log D)$.

\begin{prop}\label{prop:homogeneity}
For every local function $a\in\sO_X$ and every local logarithmic form $\theta\in \Omega^{i}_X(\log D)$, the following hold:
\[
T_\delta(a^p\theta)=a^pT_\delta(\theta),\qquad
T_{a\delta}(\theta)=a^pT_\delta(\theta).
\]
\end{prop}
\begin{proof}
The first identity follows because contraction commutes with
multiplication and $d(a^p)=\delta(a^p)=0$.
Write $\iota=\iota_\delta$, $L=L_\delta$, and
$b=(a\delta)^{p-1}(a)$. By the definition of the Lie derivative, we have
\[
L_{a\delta}=aL+da\wedge\iota.
\]
Since $L$ commutes with $\iota$, the submodule $\ker\iota$ is
preserved by $L$, by multiplication by $a$, and by $L_{a\delta}$.
Moreover, $L_{a\delta}=aL$ holds on $\ker\iota$. 
As
$\iota_{a\delta}\theta=a\iota\theta$ belongs to $\ker\iota$, we
obtain
\[
L_{a\delta}^{p-1}\iota_{a\delta}\theta
 =(aL)^{p-1}(a\iota\theta)
 =a^pL^{p-1}\iota\theta+b\iota\theta
\]
by Lemma~\ref{lem:hochschild}. Lemma~\ref{lem:hochschild} also gives
$\iota_{(a\delta)^p}\theta=a^p\iota_{\delta^p}\theta+b\iota\theta$.
Combining them, we conclude the second assertion.
\end{proof}

\begin{lem}\label{lem:closed}
The operator $T_\delta$ anticommutes with $d$:
\[
dT_\delta+T_\delta d=0.
\]
It therefore induces the maps 
\begin{align*}
   &T_{\delta}\colon B\Omega_X^i(\log D)\longrightarrow B\Omega^{i-1}_X(\log D)\quad\text{and}\quad \\
   &T_{\delta}\colon Z\Omega_X^i(\log D)\longrightarrow Z\Omega^{i-1}_X(\log D). 
\end{align*}
\end{lem}
\begin{proof}
Using \eqref{eq:lie-rules} and $dL_\delta=L_\delta d$, we obtain
\[
dT_\delta+T_\delta d=L_{\delta^p}-L_\delta^{p-1}(d\iota_\delta+\iota_\delta d)
=L_{\delta^p}-L_\delta^p=0.
\]
In particular, $T_\delta$ sends exact forms to
exact forms and closed forms to closed forms.
\end{proof}

\begin{lem}\label{lem:Leibniz}
For $\alpha\in Z\Omega^r_X(\log D)$ and $\beta\in Z\Omega^s_X(\log D)$, we have
\[
T_\delta(\alpha\wedge\beta)\equiv
T_\delta\alpha\wedge\beta+(-1)^r\alpha\wedge T_\delta\beta
\pmod{B\Omega_X^{r+s-1}(\log D)}.
\]
\end{lem}
\begin{proof}
Put $L=L_\delta$ and $\iota=\iota_\delta$. Since both forms are
closed, for $0\leq j\leq p-2$ we have
\begin{equation}\label{eq:decomposition}
    d(L^j\iota\alpha\wedge L^{p-2-j}\iota\beta)
=L^{j+1}\alpha\wedge L^{p-2-j}\iota\beta
 +(-1)^{r-1}L^j\iota\alpha\wedge L^{p-1-j}\beta.
\end{equation}

Expanding $L^{p-1}\iota(\alpha\wedge\beta)$ using
\eqref{eq:lie-rules}, we obtain
\begin{align*}
&L^{p-1}\iota(\alpha\wedge\beta)
 -(L^{p-1}\iota\alpha)\wedge\beta
 -(-1)^r\alpha\wedge L^{p-1}\iota\beta\\
&\quad=\sum_{j=0}^{p-2}\binom{p-1}{j}
 L^j\iota\alpha\wedge L^{p-1-j}\beta
 +(-1)^r\sum_{j=1}^{p-1}\binom{p-1}{j}
 L^j\alpha\wedge L^{p-1-j}\iota\beta\\
&\quad\equiv(-1)^r\sum_{j=1}^{p-1}
 \left(\binom{p-1}{j-1}+\binom{p-1}{j}\right)
 L^j\alpha\wedge L^{p-1-j}\iota\beta\\
&\quad=(-1)^r\sum_{j=1}^{p-1}\binom pj
 L^j\alpha\wedge L^{p-1-j}\iota\beta
 =0.
\end{align*}
Here the congruence is modulo
$B\Omega_X^{r+s-1}(\log D)$ and follows from
\eqref{eq:decomposition}. The final equality uses the vanishing of
$\binom pj$ in characteristic $p$ for $1\leq j\leq p-1$.

Contraction by $\delta^p$ is itself an antiderivation, so
by subtracting the identity, we obtain the assertion. 
\end{proof}

\begin{lem}\label{lem:scalar}
Let $A$ be a commutative ring of characteristic $p>0$,
let $\delta$ be a derivation of $A$, and let $f\in A$.
Then
\[
\delta^{p-1}(f^{p-1}\delta(f))
 =f^{p-1}\delta^p(f)-\delta(f)^p.
\]
\end{lem}
\begin{proof}
We first work in the universal differential polynomial ring
\[
R=\Z[x_0,x_1,x_2,\ldots],
\qquad
\delta(x_i)=x_{i+1},
\]
and set $f=x_0$. The Leibniz rule gives
\[
\delta^p(f^p)
=p\,\delta^{p-1}\bigl(f^{p-1}\delta(f)\bigr).
\]
On the other hand, by repeated application of the Leibniz rule,
\[
\delta^p(f^p)
=
\sum_{\substack{m_1,\ldots,m_p\geq 0\\
                m_1+\cdots+m_p=p}}
\frac{p!}{m_1!\cdots m_p!}
\prod_{i=1}^p\delta^{m_i}(f).
\]
We group the summands according to the action of the cyclic group
of order $p$ on the tuples $(m_1,\ldots,m_p)$ by cyclic permutation.
All summands in a given orbit have the same multinomial coefficient
and the same monomial. Since $p$ is prime, every orbit has size $p$
except the orbit of $(1,\ldots,1)$, which has size one.

The orbit of $(p,0,\ldots,0)$ contributes
\[
p\,f^{p-1}\delta^p(f),
\]
whereas the tuple $(1,\ldots,1)$ contributes
\[
p!\,\delta(f)^p.
\]
For every other orbit, all entries satisfy $m_i<p$. Hence
$m_1!\cdots m_p!$ is prime to $p$, so the multinomial coefficient
$p!/(m_1!\cdots m_p!)$ is divisible by $p$.
Since such an orbit has size $p$, its total contribution is
divisible by $p^2$.

Dividing the resulting identity by $p$ in $R$ and then reducing
modulo $p$, we obtain
\[
\delta^{p-1}\bigl(f^{p-1}\delta(f)\bigr)
=
f^{p-1}\delta^p(f)+(p-1)!\,\delta(f)^p
=
f^{p-1}\delta^p(f)-\delta(f)^p,
\]
where the last equality follows from Wilson's theorem.
Finally, any derivation $\delta$ of $A$, and any $f\in A$, the specialization
$x_i\mapsto\delta^i(f)$ commutes with the derivations.
Thus the same identity holds in $A$.
\end{proof}

The following proposition is a logarithmic version of \cite[Lemma 2.1]{Bezrukavnikov-Kaledin}.

\begin{prop}[Compatibility with the Cartier operator]\label{prop:compatibility}
For every closed logarithmic form $\theta$,
\begin{equation}\label{eq:compatibility}
C(T_\delta\theta)=\iota_\delta(C\theta).
\end{equation}
That is, we have a commutative diagram
\[
\begin{tikzcd}
Z\Omega^{i}_X(\log D) \arrow[d,"T_{\delta}"] \arrow[r,"C"] & \Omega^{i}_X(\log D) \arrow[d, "\iota_{\delta}"] \\
 Z\Omega^{i-1}_X(\log D) \arrow[r,"C"] & \Omega^{i-1}_X(\log D)
\end{tikzcd}    
\]
for every $\delta\in \mathcal{T}_X(-\log D)$ and for every $1\leq i\leq d$.
\end{prop}
\begin{proof}
It suffices to show the commutativity of the following diagram:
\[
\begin{tikzcd}
Z\Omega^{i}_X(\log D)/B\Omega^{i}_X(\log D) \arrow[d,"T_{\delta}"] \arrow[r,"C"] & \Omega^{i}_X(\log D) \arrow[d, "\iota_{\delta}"] \\
 Z\Omega^{i-1}_X(\log D)/B\Omega^{i-1}_X(\log D) \arrow[r,"C"] & \Omega^{i-1}_X(\log D).
\end{tikzcd}    
\]
Since $\Omega_X^{i-1}(\log D)$ is torsion-free,
it suffices to check \eqref{eq:compatibility}
at the generic point of $X$.
We may therefore assume that $D=0$.

By Lemmas~\ref{lem:closed} and \ref{lem:Leibniz}, $T_\delta$
induces an antiderivation on logarithmic de Rham cohomology.
Moreover, the Cartier operator induces an isomorphism
of graded $\sO_X$-algebras
\[
 C\colon
 Z\Omega_X^\bullet(\log D)/B\Omega_X^\bullet(\log D)
 \xlongrightarrow{\ \simeq\ }
 \bigwedge\nolimits^\bullet_{\sO_X}\Omega_X^1(\log D).
\]
Thus, it suffices to check the desired identity on
closed forms of the form $f^p$ in degree zero and
$f^{p-1}df$ in degree one.

The degree zero case is immediate, and
Lemma~\ref{lem:scalar} gives
\[
T_\delta(f^{p-1}df)
=f^{p-1}\delta^p(f)-\delta^{p-1}(f^{p-1}\delta(f))
=\delta(f)^p.
\]
Applying the Cartier operator $C$ gives the required commutativity. 
\end{proof}

\subsection{Extension for
\texorpdfstring{$(d-1)$}{(d-1)}-forms on \texorpdfstring{$F$}{F}-pure singularities}

Using Cartier contractions, we establish the
surjectivity of the $(d-1)$-st reflexive Cartier
operator for $d$-dimensional $F$-pure pairs.

\begin{thm}\label{thm:d-1}
Let $X$ be a normal variety of dimension $d\geq 2$,
and let $D$ be a reduced divisor such that $(X,D)$
is $F$-pure.
Then the $(d-1)$-st reflexive Cartier operator
\[
 Z\Omega_X^{[d-1]}(\log D)
 \xlongrightarrow{C}
 \Omega_X^{[d-1]}(\log D)
\]
is surjective.
Consequently, $(X,D)$ satisfies logarithmic
extension for $(d-1)$-forms.
\end{thm}

\begin{proof}
The second assertion follows from the first assertion
and Theorem~\ref{thm:Kaw4}.
Since the assertion is local on $X$, we may assume
that $X$ is affine and $(X,D)$ is globally $F$-split.
By Proposition~\ref{prop:dual of F-sing} (1),
we may choose a splitting
\[
 s\colon\omega_X(D)\longrightarrow F_*\omega_X(D),
 \qquad C\circ s=\id.
\]
Let $U$ be the snc locus of $(X,D)$, and take
$\alpha\in H^0(U,\Omega_U^{d-1}(\log D))$.
Choose an open covering $\{U_i\}_i$ of $U$ such that
$\omega_U(D)|_{U_i}$ is freely generated by $\eta_i$.
By \eqref{eq:top-contraction}, there is a unique
logarithmic vector field
\[
 \delta_i\in H^0(U_i,\T_{U_i}(-\log D))
\]
such that $\alpha|_{U_i}=\iota_{\delta_i}\eta_i$.
By Lemma~\ref{lem:closed}, we can set
\[
 \beta_i\coloneqq T_{\delta_i}(s(\eta_i))
 \in H^0(U_i,Z\Omega_{U_i}^{d-1}(\log D)).
\]
By Proposition~\ref{prop:compatibility}, we have
\[
 C(\beta_i)=\alpha|_{U_i}.
\]

On $U_i\cap U_j$, we can write $\eta_j=u_{ij}\eta_i$
for a unit
$u_{ij}\in H^0(U_i\cap U_j,\sO_{U_i\cap U_j}^\times)$.
By the uniqueness of $\delta_i$, we obtain
\[
 \delta_j=u_{ij}^{-1}\delta_i.
\]
Since $s$ is $\sO_X$-linear with respect to the
Frobenius module structure, we have
\[
 s(\eta_j)=u_{ij}^ps(\eta_i).
\]
Therefore, Proposition~\ref{prop:homogeneity} yields
\[
 \begin{aligned}
 \beta_j
 &=T_{u_{ij}^{-1}\delta_i}(u_{ij}^ps(\eta_i))\\
 &=u_{ij}^{-p}u_{ij}^pT_{\delta_i}(s(\eta_i))\\
 &=\beta_i.
 \end{aligned}
\]
Thus, the local sections $\beta_i$ glue to a global
section
\[
 \beta\in H^0(U,Z\Omega_U^{d-1}(\log D))
\]
such that $C(\beta)=\alpha$.
Since $X$ is affine, the reflexive Cartier operator
on $X$ is surjective, as desired.
\end{proof}

\begin{rem}\label{rem:special d-1}
The proof of Theorem~\ref{thm:d-1} relies on a special feature of forms of degree $d-1$. On the snc locus $U$, contraction with a local
generator $\eta$ of $\omega_U(D)$ gives an isomorphism
\[
\mathcal T_U(-\log D)
\xlongrightarrow{\ \sim\ }
\Omega_U^{d-1}(\log D),
\qquad
\delta\longmapsto\iota_\delta\eta.
\]
Thus a given $(d-1)$-form determines $\delta$ uniquely.

On the other hand, in lower degrees, although a given
differential form uniquely determines a polyvector field
once $\eta$ is fixed, its expression as a sum of
decomposable polyvector fields is generally nonunique.
Since Cartier contractions are not additive in the
vector fields in general, the resulting sums of
iterated Cartier contractions need not be independent
of the chosen decomposition.
Consequently, the same gluing argument no longer applies.
\end{rem}

\subsection{A Lipman--Zariski-type theorem}

As explained in Remark~\ref{rem:special d-1},
the argument deducing the surjectivity of the
reflexive Cartier operator from the splitting of
the top-degree Cartier operator is specific to
forms of degree $d-1$.
However, if the logarithmic tangent sheaf
$\T_X(-\log D)$ is free, we can show that the
reflexive Cartier operators are split surjective
in all degrees.

\begin{thm}\label{thm:Lipman-Zariski}
Let $X$ be a normal variety of dimension $d$ and
let $D$ be a reduced divisor such that $(X,D)$ is
globally $F$-split.
If $\T_X(-\log D)$ is free, then the $i$-th reflexive
Cartier operator
\[
 Z\Omega_X^{[i]}(\log D)
 \xlongrightarrow{C}
 \Omega_X^{[i]}(\log D)
\]
is split surjective for all $i\geq 0$.
Consequently, $(X,D)$ is Frobenius liftable.

In particular, if $(X,D)$ is $F$-pure and
$\T_X(-\log D)$ is locally free, then $(X,D)$
is locally Frobenius liftable.
\end{thm}

\begin{proof}
Let $j\colon U\longhookrightarrow X$ be the inclusion
of the snc locus of $(X,D)$.
For every global logarithmic vector field $\delta$,
we denote by $T_\delta$ the induced map
\[
 j_*T_{\delta|_U}\colon
 Z\Omega_X^{[i]}(\log D)
 \longrightarrow
 Z\Omega_X^{[i-1]}(\log D).
\]
By Proposition~\ref{prop:compatibility}, this map
is compatible with the reflexive Cartier operator.

Choose a basis
\[
 \delta_1,\ldots,\delta_d
 \in H^0(X,\T_X(-\log D))
\]
and its dual basis
\[
 \alpha_1,\ldots,\alpha_d
 \in H^0(X,\Omega_X^{[1]}(\log D)).
\]
Since $\Omega_X^{[1]}(\log D)$ is free,
both $\Omega_X^{[i]}(\log D)$ and
$\bigwedge^i\Omega_X^{[1]}(\log D)$ are reflexive.
As they are naturally isomorphic on $U$, we have
\[
 \Omega_X^{[i]}(\log D)
 \simeq\bigwedge^i\Omega_X^{[1]}(\log D)
\]
for all $i\geq 0$.
In particular,
$\eta=\alpha_1\wedge\cdots\wedge\alpha_d$
generates $\omega_X(D)$.

By Proposition~\ref{prop:dual of F-sing} (1),
there exists an $\sO_X$-module homomorphism
\[
 s\colon\omega_X(D)\longrightarrow F_*\omega_X(D)
\]
such that $C\circ s=\id$.
Let $\theta=s(\eta)$.

Fix $0\leq q\leq d$.
Let $I=\{i_1<\cdots<i_q\}\subseteq\{1,\ldots,d\}$
and write its complement as
$J=\{j_1<\cdots<j_{d-q}\}$.
Choose the sign $\epsilon_I\in\{1,-1\}$ so that
\[
 \epsilon_I\iota_{\delta_{j_{d-q}}}\cdots
 \iota_{\delta_{j_1}}(\eta)
 =
 \alpha_{i_1}\wedge\cdots\wedge\alpha_{i_q}.
\]
Set
\[
 \theta_I\coloneqq
 \epsilon_I T_{\delta_{j_{d-q}}}\cdots
 T_{\delta_{j_1}}(\theta)
 \in H^0(X,Z\Omega_X^{[q]}(\log D)).
\]
By Proposition~\ref{prop:compatibility}, we obtain
\[
 C(\theta_I)
 =\alpha_{i_1}\wedge\cdots\wedge\alpha_{i_q}.
\]
Define an $\sO_X$-module homomorphism
\[
 \Phi\colon
 \Omega_X^{[q]}(\log D)
 \longrightarrow Z\Omega_X^{[q]}(\log D),
 \qquad
 \alpha_{i_1}\wedge\cdots\wedge\alpha_{i_q}
 \longmapsto\theta_I.
\]
Then $C\circ\Phi=\id$, and hence the first
assertion holds.
The second assertion follows from
Theorem~\ref{thm:F-liftable criterion}.
The last assertion follows by applying the preceding
assertions to sufficiently small affine open subsets
of $X$.
\end{proof}

\section{Extension for one-forms on \texorpdfstring{$F$}{F}-pure and \texorpdfstring{$F$}{F}-rational singularities}\label{section:SFR}

In this section, we descend the surjectivity of the
reflexive Cartier operator to degree one for
$F$-rational varieties that are $F$-pure in codimension
two, thereby establishing logarithmic extension for
one-forms.

The descent is carried out on suitable purely
inseparable covers. To recover the information obtained
on these covers on the original variety, we use the
following lemma, in which $F$-rationality plays an
essential role.

\begin{lem}\label{lem:socle}
Let $(S,\n)$ be an $F$-finite local domain of positive
dimension $d$ admitting a canonical module $\omega_S$.
Suppose that $S$ is $F$-rational and $F$-pure.
Then the restricted Frobenius trace
\[
 \Tr_F\colon
 F_*(\n\omega_S)\longrightarrow\omega_S
\]
is surjective.
Equivalently, we have
\[
 \im\bigl(
 F\colon H^d_\n(S)
 \longrightarrow F_*H^d_\n(S)
 \bigr)
 \cap F_*\bigl(\Soc_S H^d_\n(S)\bigr)=0.
\]
\end{lem}

\begin{proof}
Since $F$-purity and $F$-rationality are preserved
under completion and the Frobenius trace is compatible
with completion, we may assume that $S$ is complete.

We first establish the equivalence of the two assertions.
Set $M=H^d_\n(S)$, and let $(-)^\vee$ denote Matlis
duality.
Dualizing the exact sequence
\[
 0\longrightarrow\Soc_S M\longrightarrow M
 \xrightarrow{(a_1,\ldots,a_l)} M^{\oplus l},
\]
where $\n=(a_1,\ldots,a_l)$, yields
\[
 (M/\Soc_S M)^\vee=\n M^\vee
 \quad\text{inside }M^\vee.
\]
Since $S$ is $F$-pure, the Frobenius map
$M\longrightarrow F_*M$ is injective.
Thus, the second assertion is equivalent to the
injectivity of the composite
\[
 M\xhookrightarrow{F}F_*M
 \longrightarrow F_*(M/\Soc_S M).
\]
By Matlis duality, this is equivalent to the
surjectivity of the restricted Frobenius trace
\[
 \Tr_F\colon F_*(\n\omega_S)\longrightarrow\omega_S.
\]

Suppose that this map is not surjective.
Since $S$ is $F$-pure, we have a section
\[
 s\colon\omega_S\longrightarrow F_*\omega_S
\]
of $\Tr_F$.
By assumption, we can take
\[
 v\in\omega_S\setminus\Tr_F(F_*(\n\omega_S)).
\]
Since $\Tr_F(s(v))=v$, we have
\[
 s(v)\notin F_*(\n\omega_S).
\]

Since $S$ is normal and $\omega_S$ is a rank-one
reflexive module, we regard $\omega_S$ as an
$S$-submodule of $\mathrm{Frac}(S)$.
Write $s(v)=F_*w$ for some $w\in\omega_S$.

Fix a height-one prime ideal $\p$ of $S$.
Since $S_\p$ is a discrete valuation ring, we can
choose a generator $u$ of $(\omega_S)_\p$ over $S_\p$.
Write $v=bu$ for some $b\in S_\p$ and
$s(u)=F_*w'$ for some $w'\in(\omega_S)_\p$.
By the $S_\p$-linearity of $s$, we have
\[
 w=b^pw',
\]
and hence
\[
 \frac{w}{v}
 =b^{p-1}\frac{w'}{u}\in S_\p.
\]
Since this holds for every height-one prime ideal
$\p$ and $S$ is normal, we obtain
\[
 \frac{w}{v}\in
 \bigcap_{\substack{\p\in\Spec S\\
                   \operatorname{ht}\p=1}}
 S_\p=S.
\]
Since $w\notin\n\omega_S$, we have
\[
 \frac{w}{v}\in S\setminus\n=S^\times.
\]
It follows that $b$ is a unit in $S_\p$ for every
height-one prime ideal $\p$.
Thus, the inclusion
\[
 Sv\longhookrightarrow\omega_S
\]
is an isomorphism in codimension one.
Since both modules are reflexive, it is an
isomorphism.
Hence $S$ is Gorenstein.

Since $\omega_S$ is free of rank one and the
restricted trace is not surjective, we have
\[
 \Tr_F(F_*(\n\omega_S))\subseteq\n\omega_S.
\]
Iterating the Frobenius trace, we obtain
\[
 \Tr_{F^e}(F_*^e(\n\omega_S))\subseteq\n\omega_S
\]
for every $e\geq1$.

On the other hand, since $S$ is $F$-rational,
for any $0\neq c\in\n$, there exists $e\geq1$
such that
\[
 \omega_S
 =\Tr_{F^e}(F_*^e(c\omega_S))
 \subseteq\Tr_{F^e}(F_*^e(\n\omega_S))
 \subseteq\n\omega_S,
\]
a contradiction to Nakayama's lemma.
\end{proof}

\begin{lem}\label{lem:generic-base-change}
Let $(R,\m,\kappa)$ be a Noetherian local ring
containing a field $K$ such that $\kappa/K$ is finite.
Let $\lambda$ be an indeterminate and set
\[
 R'\coloneqq R[\lambda]_{\m R[\lambda]}.
\]
Then, for every $\m$-power torsion $R$-module $M$,
the natural map
\[
 M\otimes_K K(\lambda)
 \longrightarrow M\otimes_R R'
\]
is an isomorphism.
Moreover, if $L\subseteq K$ is a subfield such that
$K/L$ is finite, then we have natural isomorphisms
\[
 M\otimes_L L(\lambda)
 \simeq M\otimes_K K(\lambda)
 \simeq M\otimes_R R'.
\]
\end{lem}

\begin{proof}
Since
\[
 R\otimes_K K(\lambda)
 \simeq
 (K[\lambda]\setminus\{0\})^{-1}R[\lambda]
\]
and
\[
 K[\lambda]\setminus\{0\}
 \subseteq R[\lambda]\setminus\m R[\lambda],
\]
the natural map
\[
 R\otimes_K K(\lambda)\longrightarrow R'
\]
is a localization. In particular, it is flat.

Since $\kappa/K$ is finite, the ring
\[
 \kappa\otimes_K K(\lambda)
 \simeq
 (K[\lambda]\setminus\{0\})^{-1}\kappa[\lambda]
\]
is a finite-dimensional domain over $K(\lambda)$,
and hence is a field by
\cite[\href{https://stacks.math.columbia.edu/tag/00GS}
{Tag 00GS}]{stacks-project}.
Thus, the natural maps induce isomorphisms
\[
 \frac{R\otimes_K K(\lambda)}
 {\m(R\otimes_K K(\lambda))}
 \simeq
 \kappa\otimes_K K(\lambda)
 \simeq\kappa(\lambda)
 \simeq R'/\m R'.
\]

Since $M\otimes_K K(\lambda)$ is an
$\m(R\otimes_K K(\lambda))$-power torsion module,
we obtain natural isomorphisms
\begin{align*}
 M\otimes_K K(\lambda)
 &\simeq
 (M\otimes_K K(\lambda))
 \otimes_{R\otimes_K K(\lambda)}R'\\
 &\simeq
 \bigl(M\otimes_R(R\otimes_K K(\lambda))\bigr)
 \otimes_{R\otimes_K K(\lambda)}R'\\
 &\simeq M\otimes_R R',
\end{align*}
where the first isomorphism follows from
\cite[\href{https://stacks.math.columbia.edu/tag/05E9}
{Tag 05E9}]{stacks-project}.

For the second assertion, since $K/L$ is finite,
the natural map
\[
 K\otimes_L L(\lambda)\longrightarrow K(\lambda)
\]
is an isomorphism by the same argument as above.
Hence we obtain
\[
 \begin{aligned}
 M\otimes_L L(\lambda)
 &\simeq M\otimes_K(K\otimes_L L(\lambda))\\
 &\simeq M\otimes_K K(\lambda)\\
 &\simeq M\otimes_R R',
 \end{aligned}
\]
as desired.
\end{proof}

\begin{thm}\label{thm:codim 2}
    Let
$(R,\m,\kappa)$ be a two-dimensional $F$-pure and $F$-rational local domain
essentially of finite type over $k$. Set $X=\Spec R$. Then
\[
Z\Omega^{[1]}_{X}\xlongrightarrow{C}\Omega^{[1]}_{X}
\]
is surjective.
\end{thm}
\begin{proof}
Throughout the proof, all differential forms are
taken over $k$.
Set $U\coloneqq X\setminus\{\m\}$.
Since $R$ is a two-dimensional normal local domain,
$U$ is regular.
Put $r=\operatorname{trdeg}_k\kappa$, so that
\[
 d\coloneqq\operatorname{trdeg}_k\mathrm{Frac}(R)=r+2.
\]
The case $r=0$ follows from Theorem~\ref{thm:d-1}
by localization.
Henceforth assume $r\geq1$. 

\medskip\noindent\textit{Step 1. }
The short exact sequence
\[
 0\longrightarrow B\Omega_U^1
 \longrightarrow Z\Omega_U^1
 \xlongrightarrow{C}\Omega_U^1
 \longrightarrow0.
\]
gives
\[
 H^0(U,Z\Omega^1_{U})\xlongrightarrow{C}H^0(U,\Omega^1_{U})
 \xlongrightarrow{\partial_C}H^1(U,B\Omega^1_{U}).
\]
It suffices to show that $\partial_C=0$.
Since $H^2(U,\sO_U)\simeq H^3_\m(R)=0$, the short exact sequence
\[0\longrightarrow\sO_U\xlongrightarrow{F}F_*\sO_U\xlongrightarrow{d}B\Omega^1_{U}\longrightarrow0\]
gives a natural isomorphism of additive groups
\begin{equation}\label{eq:obstruction}
 H^1(U,\sO_U)/F(H^1(U,\sO_U))
 \xlongrightarrow{d,\simeq} H^1(U,B\Omega^1_{U})
\end{equation}
Fix $\alpha\in H^0(U,\Omega^1_{U})$ and choose
$z\in H^1(U,\sO_U)$ such that $\partial_C(\alpha)=dz$.
It suffices to show that
$z\in F(H^1(U,\sO_U))$.

\medskip\noindent\textit{Step 2. }
Choose lifts $t_1,\ldots,t_r\in R$ of a separating transcendence basis
of $\kappa/k$. 
Since $t_1,\ldots,t_r\in R/\m$ is algebraically independent, 
every nonzero polynomial in the $t_i$ over $k$ is a unit of $R$. Thus
$K=k(t_1,\ldots,t_r)\subseteq R$. Set
\[
 S=R\otimes_K K^{1/p}
 \simeq R[s_1,\ldots,s_r]/(s_1^p-t_1,\ldots,s_r^p-t_r).
\]
Then $S$ is finite free over $R$, with basis $s^I=\prod_i s_i^{I_i}$,
$0\leq I_i<p$. 
Since $\kappa/K$ is finite separable, the ring
\[
 S/\m S\simeq\kappa\otimes_K K^{1/p}
\]
is reduced; see
\cite[\href{https://stacks.math.columbia.edu/tag/030W}
{Tag 030W}]{stacks-project}.
Moreover, since $\Spec S\to\Spec R$ is a universal
homeomorphism, $S/\m S$ is a field.
In particular, $(S,\m S)$ is a local ring and
the closed fiber of $R\to S$ is regular.
Thus, $S$ is $F$-pure by
\cite[Theorem~2.2(i)]{DPS}.
By \cite[lemma 4.1]{DPS}, $S$ is also $F$-rational.
In particular, $S$ is a two-dimensional normal
local domain, and its punctured spectrum $U_S$
is regular.
Write $\pi\colon U_S\to U$ for the base change of the punctured spectrum.

Consider the $R$-derivations $D_i=\partial/\partial s_i$. 
By Proposition~\ref{prop:compatibility},
we obtain the following commutative diagram
\[
\begin{tikzcd}[column sep=large,row sep=large]
 &
 H^0(U_S,Z\Omega^{d-1}_{U_S})
 \arrow[r,"T_{D_r}\cdots T_{D_1}"]
 \arrow[d,"C"',two heads]&
 H^0(U_S,Z\Omega^1_{U_S})
 \arrow[d,"C"]\\
 H^0(U,\Omega^1_{U})
 \arrow[r,"ds_1\wedge\cdots\wedge ds_r
          \wedge\pi^*(-)"]
 \arrow[rr,"\pi^*"',bend right=10]&
 H^0(U_S,\Omega^{d-1}_{U_S})
 \arrow[r,"\iota_{D_r}\cdots\iota_{D_1}"]&
 H^0(U_S,\Omega^1_{U_S}).
\end{tikzcd}
\]
The middle vertical map is surjective by
Theorem~\ref{thm:d-1}, applied after localization.
The lower triangle commutes since
$D_i(s_j)=\delta_{ij}$ and $D_i$ annihilates
pullbacks from $U$.
Since the left vertical Cartier operator is
surjective, a diagram chase yields
\[
 \im\pi^*\subseteq\im (C\colon H^0(U_S,Z\Omega^1_{U_S})\longrightarrow H^0(U_S,\Omega^1_{U_S})).
\]
By naturality of the Cartier operator, we have the following commutative diagram:
\[
\begin{tikzcd}[column sep=normal,row sep=large]
 H^0(U,Z\Omega^1_{U})
 \arrow[r,"C"]
 \arrow[d,"\pi^*"']&
 H^0(U,\Omega^1_{U})
 \arrow[r,"\partial_C"]
 \arrow[d,"\pi^*"]&
 H^1(U,B\Omega^1_{U})
 \arrow[d,"\pi^*"]&
 \dfrac{H^1(U,\sO_U)}{F(H^1(U,\sO_U))}
 \arrow[l,"\simeq"',"d"]
 \arrow[d,"\pi^*"]\\
 H^0(U_S,Z\Omega^1_{U_S})
 \arrow[r,"C"']&
 H^0(U_S,\Omega^1_{U_S})
 \arrow[r,"\partial_{C,S}"']&
 H^1(U_S,B\Omega^1_{U_S})&
 \dfrac{H^1(U_S,\sO_{U_S})}
 {F_S(H^1(U_S,\sO_{U_S}))}
 \arrow[l,"\simeq","d"'].
\end{tikzcd}
\]
Since $\pi^*(\partial_{C}(\alpha))=\partial_{C,S}(\pi^*\alpha)=0$ and $\partial_{C}(\alpha)=dz$, it follows that $z\in F_S(H^1(U_S,\sO_{U_S}))$.

We compute $F_S(H^1(U_S,\sO_{U_S}))$.
By flat base change, 
\[
 H^1(U_S,\sO_{U_S})=\bigoplus_I s^I H^1(U,\sO_U).
\]
Since $s_i^p=t_i\in R$, the Frobenius map $F_S$
sends every direct summand
$s^I H^1(U,\sO_U)$ into the direct summand
corresponding to $I=0$, and we have
\[
 F_S(H^1(U_S,\sO_{U_S}))
 =\bigoplus_I t^I F(H^1(U,\sO_U))\subseteq H^1(U,\sO_U)\subseteq H^1(U_S,\sO_{U_S}).
\]
Note that since $F_S$ acts injectively on $H^1(U_S,\sO_{U_S})\simeq H^2_{\m S}(S)$, the images of
the direct summands under $F_S$ again form a direct sum.
Set
\[
 V_t\coloneqq F_S(H^1(U_S,\sO_{U_S}))=\bigoplus_I t^I F(H^1(U,\sO_U)).
\]
Therefore, we have
\[
 \pi^*z\in F_S(H^1(U_S,\sO_{U_S}))=V_t.
\]

\medskip\noindent\textit{Step 3. }
By the $p$-linearity of Frobenius,
$F(H^1(U,\sO_U))$ is a $K^p$-vector space.
Since $k$ is perfect and $K=k(t_1,\ldots,t_r)$,
we have the decomposition
\[
 K=\bigoplus_I K^pt^I.
\]
Thus, by the definition of $V_t$, the multiplication
map induces an isomorphism
\[
 K\otimes_{K^p}F(H^1(U,\sO_U))
 \xrightarrow{\ \simeq\ }V_t.
\]
We then define the $K^p$-linear map
\[
 \frac{\partial}{\partial t_j}\colon V_t\longrightarrow V_t
\]
so that the following diagram commutes:
\[
\begin{tikzcd}[column sep=large,row sep=large]
 K\otimes_{K^p}F(H^1(U,\sO_U))
 \arrow[r,"\frac{\partial}{\partial t_j}\otimes\mathrm{id}"]
 \arrow[d,"\simeq"']&
 K\otimes_{K^p}F(H^1(U,\sO_U))
 \arrow[d,"\simeq"]\\
 V_t
 \arrow[r,"\frac{\partial}{\partial t_j}"']&
 V_t.
\end{tikzcd}
\]
Then we have
\begin{equation}\label{eq:def of partial}
    \frac{\partial(t^Iv)}{\partial t_j}
 =
 \frac{\partial t^I}{\partial t_j}\cdot v
\end{equation}
for every $v\in F(H^1(U,\sO_U))$.
Tensoring the exact sequence
\[0\longrightarrow K^p\longrightarrow K\xlongrightarrow{(\partial/\partial t_j)_j}K^{\oplus r}\]
with $F(H^1(U,\sO_U))$ over $K^p$ gives an exact sequence
\begin{equation}\label{eq:derivative}
 0\longrightarrow F(H^1(U,\sO_U))\longrightarrow V_t
 \xlongrightarrow{(\partial/\partial t_j)_j}V_t^{\oplus r}.
\end{equation}
Therefore, it suffices to show that $\frac{\partial z}{\partial t_j}=0$ for all $j$.

\medskip\noindent\textit{Step 4. }
Fix $j$ and $g\in\m$, and let $\lambda$ be an indeterminate. Set
\[
 R'=R[\lambda]_{\m R[\lambda]},\qquad
 U'=\Spec R'\setminus\{\m R'\}.
\]
The ring $R'$ is again two-dimensional and
essentially of finite type over $k$.
Since the flat local map $R\to R'$ has
geometrically regular closed fiber
$\kappa(\lambda)$, the ring $R'$ is
$F$-rational and $F$-pure by
\cite[Theorem~2.2]{DPS}.

Since $H^1(U,\sO_U)\simeq H^2_\m(R)$
is an $\m$-power torsion $R$-module and $K/K^p$ is finite,
Lemma~\ref{lem:generic-base-change} yields natural
isomorphisms
\[
 H^1(U',\sO_{U'})\simeq H^1(U,\sO_U)\otimes_R R'
\simeq H^1(U,\sO_U)\otimes_K K(\lambda)
\simeq H^1(U,\sO_U)\otimes_{K^p}K^p(\lambda),
\]
where the first isomorphism follows from flat
base change.
Under the above identifications, the Frobenius action
on $H^1(U',\sO_{U'})$ is induced by the Frobenius
actions on both tensor factors.
Since $K(\lambda)^p=K^p(\lambda^p)$, we obtain
\begin{equation}\label{eq:generic-frobenius}
 F_{R'}(H^1(U',\sO_{U'}))
 =
 F(H^1(U,\sO_U))\otimes_{K^p}K^p(\lambda^p).
\end{equation}

Let $t(\lambda)$ be obtained from $t$ by replacing $t_j$ with
$t_j+\lambda g$. As $g\in\m$, the tuple $(t(\lambda),\lambda)$
lifts the separating transcendence basis
$(\bar t_1,\ldots,\bar t_r,\lambda)$ of $\kappa(\lambda)/k$.
Let $\pi'\colon U'\to U$ be the natural morphism.

By the naturality of the Cartier operator and
the differential map, we have the following
commutative diagram:
\[
\begin{tikzcd}[column sep=large,row sep=large]
 H^0(U,\Omega^1_{U/k})
 \arrow[r,"\partial_C"]
 \arrow[d,"(\pi')^*"']&
 H^1(U,B\Omega^1_{U/k})
 \arrow[d,"(\pi')^*"]&
 H^1(U,\sO_U)
 \arrow[l,"d"']
 \arrow[d,"(\pi')^*"]\\
 H^0(U',\Omega^1_{U'/k})
 \arrow[r,"\partial_{C,U'}"']&
 H^1(U',B\Omega^1_{U'/k})&
 H^1(U',\sO_{U'})
 \arrow[l,"d"].
\end{tikzcd}
\]
Since $\partial_C(\alpha)=d(z)$, the commutativity
of the diagram yields
\[
 \partial_{C,U'}((\pi')^*\alpha)
 =d((\pi')^*z).
\]
and in particular $(\pi')^*z=z\otimes1$ represents the obstruction of $(\pi')^*\alpha$ on $U'$ to the lifting via the Cartier operator.

Applying Step~2 to $R'$ and the tuple
$(t(\lambda),\lambda)$, we obtain
\[
 z\otimes1\in
 \sum_{I,\,0\leq a<p}
 t(\lambda)^I\lambda^a
 F_{R'}\bigl(H^1(U',\sO_{U'})\bigr).
\]
Using \eqref{eq:generic-frobenius}
and 
$K^p(\lambda)
 =
 \bigoplus_{a=0}^{p-1}\lambda^a K^p(\lambda^p)$,
we obtain
\[
 z\otimes1
 \in
 \sum_{I,\,0\leq a<p}t(\lambda)^I\lambda^a
 \bigl(
 F(H^1(U,\sO_U))\otimes_{K^p}K^p(\lambda^p)
 \bigr)=
 \sum_I t(\lambda)^I
 \bigl(
 F(H^1(U,\sO_U))\otimes_{K^p}K^p(\lambda)
 \bigr).
\]
Using the direct sum decomposition of $V_t$,
we define a $K^p[\lambda]$-linear map
\[
 \Phi_\lambda\colon
 V_t\otimes_{K^p}K^p[\lambda]
 \longrightarrow
 H^1(U,\sO_U)\otimes_{K^p}K^p[\lambda],\qquad
 t^Iv\otimes1\longmapsto
 t(\lambda)^I(v\otimes1)
\]
for every $v\in F(H^1(U,\sO_U))$.
Then we have
\[\im\bigl(
 \Phi_\lambda\otimes_{K^p[\lambda]}K^p(\lambda)
 \bigr)=
 \sum_I t(\lambda)^I
 \bigl(
 F(H^1(U,\sO_U))
 \otimes_{K^p}K^p(\lambda)
 \bigr).
\]
and hence
\begin{equation}\label{eq:generic-image}
 z\otimes1\in
 \im\bigl(
 \Phi_\lambda\otimes_{K^p[\lambda]}K^p(\lambda)
 \bigr).
\end{equation}
Let
\[
 \Phi'_0\coloneqq
 \left.\frac{\partial\Phi_\lambda}{\partial\lambda}
 \right|_{\lambda=0}\colon V_t\longrightarrow H^1(U,\sO_U)
\]
denote the $K^p$-linear map obtained by formally
differentiating $\Phi_\lambda$ with respect to
$\lambda$ and evaluating at $\lambda=0$.
Then we have
\[
 t(\lambda)^I
 =
 \left(\prod_{i\neq j}t_i^{I_i}\right)
 (t_j+\lambda g)^{I_j}\equiv
 t^I+\lambda g\frac{\partial}{\partial t_j}(t^I)
 \pmod{\lambda^2}.
\]
and hence, for every $v\in F(H^1(U,\sO_U))$,
\[
 \Phi_\lambda(t^Iv\otimes1)\equiv t^Iv\otimes1+
 g\frac{\partial t^I}{\partial t_j}v\otimes\lambda\overset{\eqref{eq:def of partial}}{=}t^Iv\otimes1+
 g\frac{\partial(t^Iv)}{\partial t_j}
 \otimes\lambda
 \pmod{\lambda^2}.
\]
Thus, comparing the constant and linear terms with
respect to $\lambda$, we obtain
\begin{equation}\label{eq:first-order}
 \Phi_0=\text{inclusion},\qquad
 \Phi'_0=g\frac{\partial}{\partial t_j}.
\end{equation}

\medskip
\noindent
\medskip
\noindent
\textit{Step 5.}
Consider an induced map
\[
 \Phi_\lambda\colon
 V_t\otimes_{K^p}K^p[\lambda]_{(\lambda)}
 \longrightarrow
 H^1(U,\sO_U)\otimes_{K^p}K^p[\lambda]_{(\lambda)},\qquad
 t^Iv\otimes1\mapsto
 t(\lambda)^I(v\otimes1).
\]
Since both the source and the target of $\Phi_\lambda$
are free over $K^p[\lambda]_{(\lambda)}$ and its reduction
modulo $\lambda$ is injective by \eqref{eq:first-order},
$\Phi_\lambda$ is universally injective by
\cite[\href{https://stacks.math.columbia.edu/tag/05FQ}{Tag 05FQ}]{stacks-project}.
In particular, $\mathrm{coker}\Phi_\lambda$ is flat over
$K^p[\lambda]_{(\lambda)}$ by
\cite[\href{https://stacks.math.columbia.edu/tag/058P}{Tag 058P}]{stacks-project}.
Then we obtain the following
commutative diagram with exact rows, where all
vertical arrows are injective:
\[
\begin{tikzcd}[column sep=small,row sep=large]
0\arrow[r]&
V_t\otimes_{K^p}K^p[\lambda]_{(\lambda)}
\arrow[r,"\Phi_\lambda"]
\arrow[d,hook]&
H^1(U,\sO_U)\otimes_{K^p}K^p[\lambda]_{(\lambda)}
\arrow[r]
\arrow[d,hook]&
\mathrm{coker}\Phi_\lambda
\arrow[r]
\arrow[d,hook]&0\\
0\arrow[r]&
V_t\otimes_{K^p}K^p(\lambda)
\arrow[r]
&
H^1(U,\sO_U)\otimes_{K^p}K^p(\lambda)
\arrow[r]&
(\mathrm{coker}\Phi_\lambda)
\otimes_{K^p[\lambda]_{(\lambda)}}K^p(\lambda)
\arrow[r]&0.
\end{tikzcd}
\]
By \eqref{eq:generic-image}, we have
\[
 z\otimes1\in
 \im\bigl(
 \Phi_\lambda\otimes_{K^p[\lambda]_{(\lambda)}}
 K^p(\lambda)
 \bigr).
\]
Since the right vertical arrow in the above diagram
is injective, we obtain
\[
 z\otimes1\in\im\Phi_\lambda.
\]
Reducing modulo $\lambda^2$, we find $v_0,v_1\in V_t$
such that, by \eqref{eq:first-order},
\[z\otimes1
 \equiv\Phi_\lambda(v_0\otimes1+v_1\otimes\lambda)
 \equiv v_0\otimes1+
 \left(v_1+g\frac{\partial v_0}{\partial t_j}\right)
 \otimes\lambda
 \pmod{\lambda^2}.
 \]
Comparing the constant and linear terms, we obtain
\[
 v_0=z,\qquad
 v_1=-g\frac{\partial v_0}{\partial t_j}.
\]
Thus, we obtain
\[
 g\frac{\partial z}{\partial t_j}\in V_t
\]
for every $g\in\m$.
To conclude, we establish the following claim.

\begin{cl}
The following holds:
\begin{enumerate}
    \item $V_t\cap\Soc_R H^1(U,\sO_U)=0$
    \item $V_t$ contains no nonzero $R$-submodule.
\end{enumerate}
\end{cl}
\begin{proof}
   Since the maximal ideal of $S$ is $\m S$, there is an inclusion
\[
 \Soc_R H^1(U,\sO_U)\longhookrightarrow
 \Soc_S H^1(U_S,\sO_{U_S}).
\]
Recall that $H^1(U_S,\sO_{U_S})=H^2_\m(S)$.
Applying Lemma~\ref{lem:socle} to $S$,
\begin{equation}\label{eq:socle-zero}
 V_t\cap\Soc_R H^1(U,\sO_U)
 \subseteq
 F_S(H^1(U_S,\sO_{U_S}))
 \cap\Soc_S H^1(U_S,\sO_{U_S})
 =0,
\end{equation}
If there exists a nonzero $R$-submodule $M\subseteq V_t$, then since $M\subseteq V_t\subseteq H^1(U,\sO_U)\simeq H^2_\m(R)$ is $\m$-power torsion, it follows that $M\cap \Soc_R H^1(U,\sO_{U})\neq 0$, a contradiction.
Thus, the claim holds.
\end{proof}

By Claim (2), the $R$-submodule
\[
 \m\frac{\partial z}{\partial t_j}\subseteq V_t
\]
is zero.
Hence, by Claim (1), we obtain
\[
 \frac{\partial z}{\partial t_j}
 \in V_t\cap\Soc_R H^1(U,\sO_U)=0.
\]
Applying this for every $j$ and using
\eqref{eq:derivative}, we obtain
\[
 z\in F(H^1(U,\sO_U)),
\]
as desired.
\end{proof}

\begin{thm}\label{thm:SFR}
Let $X$ be a normal Cohen--Macaulay $F$-injective
variety of dimension $d\geq2$.
Suppose that $X$ is $F$-pure and $F$-rational
in codimension two.
Then the first reflexive Cartier operator
\[
 Z\Omega_X^{[1]}
 \xlongrightarrow{C}
 \Omega_X^{[1]}
\]
is surjective.
Consequently, $X$ satisfies logarithmic extension
for one-forms.
\end{thm}

\begin{proof}
By considering the long exact sequence of local
cohomology associated with the short exact sequence
\[
 0\longrightarrow\sO_X
 \xrightarrow{F}F_*\sO_X
 \longrightarrow\mathcal{B}
 \longrightarrow0,
\]
we see that $\mathcal{B}$ is Cohen--Macaulay.
Indeed, the Cohen--Macaulayness of $X$ and the
injectivity of Frobenius on local cohomology yield
\[
 H^i_{\m_x}(\mathcal{B}_x)=0
\]
for every $x\in X$ and every
$i<\dim\sO_{X,x}$.
In particular, $\mathcal{B}$ is reflexive, and hence
\[
 \mathcal{B}\simeq B\Omega_X^{[1]}.
\]
By Theorem~\ref{thm:codim 2}, there exists an open
immersion $j\colon U\longhookrightarrow X$ with
$\operatorname{codim}_X(X\setminus U)\geq3$
such that
\[
 0\longrightarrow B\Omega_U^{[1]}
 \longrightarrow Z\Omega_U^{[1]}
 \xrightarrow{C}\Omega_U^{[1]}
 \longrightarrow0
\]
is exact.
Since $B\Omega_X^{[1]}$ is Cohen--Macaulay
and $\operatorname{codim}_X(X\setminus U)\geq3$,
we have
\[
 R^1j_*B\Omega_U^{[1]}
 \simeq\mathcal{H}^2_{X\setminus U}(B\Omega_X^{[1]})
 =0.
\]
Pushing forward the above short exact sequence
by $j$, we obtain the desired surjectivity.
The last assertion follows from
Theorem~\ref{thm:Kaw4}.
\end{proof}

\section{Extension for \texorpdfstring{$F$}{F}-injective
singularities}\label{Section:F-injective}

In this section, we establish logarithmic extension
for one-forms on isolated $F$-injective singularities.
The surface case requires a separate argument.
Even for $F$-pure surface singularities, previous
proofs of logarithmic extension relied on the
classification of surface singularities.
Here, we give a simple, classification-free proof
based on the definition of $F$-injectivity.

\begin{lem}\label{lem:F-inj}
Let $X$ be a normal $F$-injective variety of dimension
$d\geq 2$ with only isolated singularities.
Set
\[
 \mathcal B\coloneqq
 \mathrm{coker}(\sO_X\xrightarrow{F}F_*\sO_X).
\]
Then, for every closed point $x\in X$, we have
\[
 H^i_{\m_x}(\mathcal B_x)=0
\]
for all $i<d$, where $\m_x$ is the maximal ideal
of $\sO_{X,x}$.
In particular, $\mathcal B$ is Cohen--Macaulay
and the sequence
\[
 0\longrightarrow\sO_X
 \xrightarrow{F}F_*\sO_X
 \longrightarrow B\Omega_X^{[1]}
 \longrightarrow0
\]
is exact.
\end{lem}

\begin{proof}
Fix a closed point $x\in X$.
Since $\sO_{X,x}$ is an excellent local domain
which is regular on its punctured spectrum,
it follows from \cite[Proposition 3.4]{HKSY}
that $H^j_{\m_x}(\sO_{X,x})$ has finite length
for all $j<d$.
Since $\kappa(x)/k$ is finite,
$H^j_{\m_x}(\sO_{X,x})$ is finite-dimensional
over $k$.

Since $k$ is perfect and $X$ is $F$-injective,
the Frobenius map
\[
 H^j_{\m_x}(\sO_{X,x})
 \xrightarrow{F}
 H^j_{\m_x}(F_*\sO_{X,x})
\]
is an isomorphism for all $j<d$.
By the exact sequence
\[
\begin{aligned}
 H^j_{\m_x}(\sO_{X,x})
 &\xrightarrow{F,\simeq}
 H^j_{\m_x}(F_*\sO_{X,x})
 \longrightarrow H^j_{\m_x}(\mathcal B_x)\\
 &\longrightarrow H^{j+1}_{\m_x}(\sO_{X,x})
 \xhookrightarrow{F}
 H^{j+1}_{\m_x}(F_*\sO_{X,x}),
\end{aligned}
\]
we obtain $H^j_{\m_x}(\mathcal B_x)=0$
for all $j<d$.
Thus, $\mathcal B$ is Cohen--Macaulay,
and hence reflexive.
Since $\mathcal B$ is naturally isomorphic to
$B\Omega_X^{[1]}$ on the regular locus of $X$,
we obtain
\[
 \mathcal B\simeq B\Omega_X^{[1]}
\]
by reflexivity.
This proves the last assertion.
\end{proof}

\begin{thm}\label{thm:surface}
Let $X$ be a normal $F$-injective surface.
Then the first reflexive Cartier operator
\[
 Z\Omega_X^{[1]}
 \xlongrightarrow{C}\Omega_X^{[1]}
\]
is surjective.
Consequently, $X$ satisfies logarithmic extension
for one-forms.
\end{thm}

\begin{proof}
Since the assertion is local on $X$, we may assume
that $X$ is affine and has exactly one singular point
$x\in X$.
By taking a normal projective compactification
and resolving the singularities along its boundary,
we may assume that $X$ is projective.
Note that the resulting surface is still
$F$-injective, since it is smooth along the boundary.

Since $X$ is $F$-injective, by
Proposition~\ref{prop:dual of F-sing} (3),
we have a short exact sequence
\[
 0\longrightarrow B\Omega_X^{[2]}
 \longrightarrow F_*\omega_X
 \xlongrightarrow{C}\omega_X
 \longrightarrow0.
\]
By Lemma~\ref{lem:F-inj}, we also have a short exact
sequence
\[
 0\longrightarrow\sO_X
 \xrightarrow{F}F_*\sO_X
 \longrightarrow B\Omega_X^{[1]}
 \longrightarrow0.
\]

Since $k$ is perfect, we have
$\chi(X,F_*\mathcal E)=\chi(X,\mathcal E)$
for every coherent sheaf $\mathcal E$ on $X$.
Taking Euler characteristics in the preceding
two exact sequences, we obtain
\begin{equation}\label{eq:F-inj-euler-B}
 \chi(X,B\Omega_X^{[1]})
 =
 \chi(X,B\Omega_X^{[2]})
 =
 0.
\end{equation}

Consider the exact sequences
\[
 0\longrightarrow B\Omega_X^{[1]}
 \longrightarrow Z\Omega_X^{[1]}
 \xlongrightarrow{C}\Omega_X^{[1]}
 \longrightarrow\mathrm{coker} C
 \longrightarrow0
\]
and
\[
 0\longrightarrow Z\Omega_X^{[1]}
 \longrightarrow F_*\Omega_X^{[1]}
 \xlongrightarrow{d}B\Omega_X^{[2]}
 \longrightarrow\mathrm{coker} d
 \longrightarrow0.
\]
Both cokernels are supported at $\{x\}$,
since both maps are surjective on the regular locus.

By additivity of Euler characteristics and
\eqref{eq:F-inj-euler-B}, we have
\[
\begin{aligned}
 \dim_k H^0(X,\mathrm{coker} C)
 &=\chi(X,\mathrm{coker} C)\\
 &=\chi(X,\Omega_X^{[1]})
 -\chi(X,Z\Omega_X^{[1]}),\\
 \dim_k H^0(X,\mathrm{coker} d)
 &=\chi(X,\mathrm{coker} d)\\
 &=\chi(X,Z\Omega_X^{[1]})
 -\chi(X,\Omega_X^{[1]}).
\end{aligned}
\]
Consequently,
\[
 \dim_k H^0(X,\mathrm{coker} C)
 +
 \dim_k H^0(X,\mathrm{coker} d)
 =
 0.
\]
Thus, $\mathrm{coker} C=\mathrm{coker} d=0$.
In particular, the first reflexive Cartier operator
is surjective.
The last assertion follows from
Theorem~\ref{thm:Kaw4}.
\end{proof}

Combining Theorem~\ref{thm:surface} with
Lemma~\ref{lem:F-inj}, we obtain the surjectivity
of the first reflexive Cartier operator for isolated
$F$-injective singularities of arbitrary dimension.

\begin{cor}\label{cor:isolated}
Let $X$ be a normal $F$-injective variety of
dimension $d\geq 2$ with only isolated singularities.
Then
\[
 Z\Omega_X^{[1]}
 \xlongrightarrow{C}\Omega_X^{[1]}
\]
is surjective.
Consequently, $X$ satisfies logarithmic extension
for one-forms.
\end{cor}

\begin{proof}
By Theorem~\ref{thm:surface}, we may assume
that $d\geq 3$.
Since the assertion is local on $X$, we may assume
that $X$ is affine and has exactly one singular
point $x\in X$.
Set $U\coloneqq X\setminus\{x\}$ and
\[
 \mathcal B\coloneqq
 \mathrm{coker}(\sO_X\xrightarrow{F}F_*\sO_X).
\]
By Lemma~\ref{lem:F-inj}, we have
$H^2_{\m_x}(\mathcal B_x)=0$.
Since $X$ is affine and
$\mathcal B|_U\simeq B\Omega_U^1$, we obtain
\[
 H^1(U,B\Omega_U^1)
 \simeq H^1(U,\mathcal B|_U)
 \simeq H^2_{\m_x}(\mathcal B_x)
 =0.
\]
Taking global sections of \eqref{eq:BZOmega}
for $i=1$ over $U$, we obtain the surjectivity
of the first reflexive Cartier operator.
The last assertion follows from
Theorem~\ref{thm:Kaw4}.
\end{proof}

\section{Global applications}

In this section, we study Akizuki--Nakano vanishing
for reflexive differential forms using logarithmic
extension and the surjectivity of the reflexive Cartier
operator established in Sections \ref{section:Cartier contraction} and \ref{section:SFR}.
Such vanishing does not hold in general even in
characteristic zero, but is known, for instance,
for Cohen--Macaulay log canonical projective
threefolds
\cite[Proposition 4.3 and Remark 4.4]{GKP14}
\cite[Corollary 6.6]{KSS10}.
In positive characteristic, Akizuki--Nakano vanishing
can fail even for smooth varieties.
Thus, to obtain vanishing results valid in arbitrary
positive characteristic, we impose additional
assumptions such as global $F$-splitting.

We first consider the vanishing of global sections.

\begin{prop}\label{prop:cone}
Let $X$ be a normal projective variety of positive
dimension and let $\mathcal L$ be an ample line bundle.
Set
\[
 R\coloneqq\bigoplus_{m\geq0}H^0(X,\mathcal L^m).
\]
Let $r\geq1$ and suppose that $\Spec R$ satisfies
logarithmic extension for $r$-forms.
Then
\[
 H^0(X,\Omega_X^{[i]}\otimes\mathcal L^{-1})=0
\]
for each $i\in\{r-1,r\}$.
\end{prop}

\begin{proof}
Let $U$ be the regular locus of $X$ and set
$Y\coloneqq\mathrm{Tot}(\mathcal L^{-1}|_U)$.
Let $E\subseteq Y$ be the zero section and set
$V\coloneqq Y\setminus E$.
Let $\pi\colon Y\to U$ be the natural projection
and set $\pi_V\coloneqq\pi|_V\colon V\to U$.
We denote by the subscript $m$ the weight-$m$
part with respect to the natural $\mathbb G_m$-action,
where $\mathcal L^m|_U$ has weight $m$.

Since $X$ is normal and $\mathcal L$ is ample,
the section ring $R$ is a finitely generated normal
$k$-algebra.
The natural contraction
\[
 f\colon\mathrm{Tot}(\mathcal L^{-1})
 \longrightarrow\Spec R
\]
is a proper birational morphism which is an
isomorphism away from the zero section and the
vertex of the cone.
Its reduced exceptional divisor is the zero section
of $\mathrm{Tot}(\mathcal L^{-1})$, whose restriction
to $Y$ is $E$.
Since $V$ is identified with a smooth open subset of
$\Spec R$ whose complement has codimension at least two,
we have
\[
 H^0(\Spec R,\Omega_{\Spec R}^{[r]})
 \simeq H^0(V,\Omega_V^r).
\]
Applying logarithmic extension for $r$-forms to the
proper birational morphism $f$ and restricting to $Y$,
we obtain an isomorphism
\[
 H^0(Y,\Omega_Y^r(\log E))
 \xlongrightarrow{\simeq}
 H^0(V,\Omega_V^r).
\]
Since this map is $\mathbb G_m$-equivariant, it induces
an isomorphism
\[
 H^0(Y,\Omega_Y^r(\log E))_{-1}
 \xlongrightarrow{\simeq}
 H^0(V,\Omega_V^r)_{-1}.
\]

On the other hand, we have a natural
$\mathbb G_m$-equivariant short exact sequence
\[
 0\longrightarrow\pi^*\Omega_U^r
 \longrightarrow\Omega_Y^r(\log E)
 \longrightarrow\pi^*\Omega_U^{r-1}
 \longrightarrow0.
\]
Since $\pi\colon Y\to U$ is affine and
\[
 \pi_*\sO_Y
 =\bigoplus_{m\geq0}\mathcal L^m|_U,
\]
the projection formula yields
\[
 \pi_*\pi^*\Omega_U^j
 \simeq
 \bigoplus_{m\geq0}
 \Omega_U^j\otimes\mathcal L^m|_U
\]
for every $j\geq0$.
In particular, we have
\[
 H^0(Y,\pi^*\Omega_U^j)_{-1}=0.
\]
Taking global sections and then the weight-$(-1)$
parts of the above short exact sequence, we obtain
\[
 H^0(Y,\Omega_Y^r(\log E))_{-1}=0.
\]
Consequently,
\begin{equation}\label{eq:cone-weight-vanishing}
 H^0(V,\Omega_V^r)_{-1}=0.
\end{equation}

Since
\[
 (\pi_V)_*\sO_V
 =\bigoplus_{m\in\Z}\mathcal L^m|_U,
\]
the projection formula yields
\[
 (\pi_V)_*\pi_V^*\Omega_U^i
 \simeq
 \bigoplus_{m\in\Z}
 \Omega_U^i\otimes\mathcal L^m|_U.
\]
Moreover, since $\pi_V\colon V\to U$ is smooth,
we have a natural inclusion
$\pi_V^*\Omega_U^i\longhookrightarrow\Omega_V^i$.
Taking global sections and then the weight-$(-1)$
parts, we obtain a natural injection
\begin{equation}\label{eq:cone-inclusion}
 \varphi_i\colon
 H^0(U,\Omega_U^i\otimes\mathcal L^{-1})
 \longhookrightarrow H^0(V,\Omega_V^i)_{-1}.
\end{equation}

By reflexivity, we have
\[
 H^0(X,\Omega_X^{[i]}\otimes\mathcal L^{-1})
 \simeq H^0(U,\Omega_U^i\otimes\mathcal L^{-1}).
\]
Thus, if $i=r$, the assertion immediately follows
from \eqref{eq:cone-weight-vanishing}
and \eqref{eq:cone-inclusion}.

We now assume that $i=r-1$.
Consider the $\sO_U$-linear derivation
\[
 \bigoplus_{m\in\Z}\mathcal L^m|_U
 \xlongrightarrow{
 \bigoplus_{m\in\Z}
 m\cdot\id_{\mathcal L^m|_U}}
 \bigoplus_{m\in\Z}\mathcal L^m|_U.
\]
This map satisfies the Leibniz rule since the
multiplication map
\[
 \mathcal L^m|_U\otimes_{\sO_U}\mathcal L^n|_U
 \longrightarrow\mathcal L^{m+n}|_U
\]
is compatible with the grading.
Since $\pi_V\colon V\to U$ is affine, this induces
a derivation
\[
 \delta\colon\sO_V\longrightarrow\sO_V
\]
over $U$.

Let $\iota_\delta\colon\Omega_V^j\to\Omega_V^{j-1}$
be the contraction associated with $\delta$,
and let
$L_\delta\coloneqq d\iota_\delta+\iota_\delta d$
be the associated Lie derivative.

By the definition of $\delta$, we have
\[
 L_\delta(f)=\delta(f)=mf,\qquad
 L_\delta(df)=d(L_\delta(f))=m\,df
\]
for every homogeneous local function $f$ of weight $m$.
Since $L_\delta$ satisfies the Leibniz rule
\eqref{eq:lie-rules}, we obtain
\[
 L_\delta=m\cdot\id
 \quad\text{on}\quad H^0(V,\Omega_V^i)_m
\]
for all $i\geq0$ and $m\in\Z$.
In particular, we have
\[
 L_\delta|_{H^0(V,\Omega_V^i)_{-1}}=-\id.
\]

Since $\delta$ is a derivation over $U$ and
$\varphi_i$ is induced by the natural inclusion
$\pi_V^*\Omega_U^i\longhookrightarrow\Omega_V^i$,
we have $\iota_\delta\circ\varphi_i=0$.
Thus, by the definition of $L_\delta$, we obtain
\[
 \iota_\delta\circ d\circ\varphi_i
 =L_\delta\circ\varphi_i
 -d\circ\iota_\delta\circ\varphi_i
 =-\varphi_i.
\]
Consequently, the following diagram is commutative:
\[
\begin{tikzcd}[column sep=large,row sep=large]
 H^0(U,\Omega_U^i\otimes\mathcal L^{-1})
 \arrow[r,hook,"\varphi_i"]
 \arrow[d,hook',"-\varphi_i"']
 &
 H^0(V,\Omega_V^i)_{-1}
 \arrow[d,"d"]
 \\
 H^0(V,\Omega_V^i)_{-1}
 &
 H^0(V,\Omega_V^{i+1})_{-1}
 \arrow[l,"\iota_\delta"]
\end{tikzcd}
\]
Since $i+1=r$, the lower right term vanishes by
\eqref{eq:cone-weight-vanishing}.
Since the left vertical arrow is injective, we obtain
\[
 H^0(U,\Omega_U^i\otimes\mathcal L^{-1})=0,
\]
as desired.
\end{proof}

\begin{thm}\label{thm:BSV}
    Let $X$ be a normal variety.
    \begin{enumerate}
        \item If $X$ is globally $F$-split, then
        \[
        H^0(X,\Omega^{[i]}_X\otimes \mathcal{L}^{-1})=0
        \]
        for every ample invertible sheaf $\mathcal{L}$ and each $i\in\{d-1,d\}$.
        \item If $X$ is globally $F$-regular, then
        \[
        H^0(X,\Omega^{[i]}_X\otimes \mathcal{L}^{-1})=0
        \]
        for every ample invertible sheaf $\mathcal{L}$ and each $i\in\{1, d-1,d\}$.
    \end{enumerate}
\end{thm}
\begin{proof}
Fix an ample line bundle $\mathcal L$ on $X$ and set
\[
 R\coloneqq\bigoplus_{m\geq0}H^0(X,\mathcal L^m).
\]
By \cite[Proposition 2.12]{GOST}, the affine cone $\Spec R$ is $F$-pure
(resp.~strongly $F$-regular) if $X$ is globally
$F$-split (resp.~globally $F$-regular).

Since $\dim R=d+1$, assertion (1) follows from
Theorem~\ref{thm:d-1} and Proposition~\ref{prop:cone}
with $r=d$.

If $X$ is globally $F$-regular, then $\Spec R$
also satisfies logarithmic extension for one-forms
by Theorem~\ref{thm:SFR}.
Applying Proposition~\ref{prop:cone} with $r=1$,
we obtain
\[
 H^0(X,\Omega_X^{[1]}\otimes\mathcal L^{-1})=0.
\]
This proves assertion (2).
\end{proof}

We next focus on globally $F$-split threefolds and establish the remaining Akizuki--Nakano vanishing results. 
Combining the vanishing of global sections obtained above with the surjectivity of the reflexive Cartier operator established in Theorem~\ref{thm:SFR}, we can prove the remaining vanishing results using existing techniques \cite{Kaw1, Sato-Takagi}.

\begin{thm}[{cf.~\cite[Theorem 4.5]{Kaw1} and
\cite[Proposition 3.3]{Sato-Takagi}}]
\label{thm:ANV}
Let $X$ be a normal Cohen--Macaulay projective
globally $F$-split threefold which is $F$-rational
in codimension two.
Then
\[
 H^j(X,\Omega_X^{[i]}\otimes\mathcal L^{-1})=0
\]
for every ample line bundle $\mathcal L$ and all
$i,j\geq0$ satisfying $i+j<3$.
\end{thm}

\begin{proof}
\medskip\noindent
\textit{Step 1.
$H^j(X,\mathcal L^{-1})=0$ for all $j<3$.}

Since $X$ is globally $F$-split, we have a split
surjection
\[
 F_*^e\omega_X\xlongrightarrow{\Tr_{F^e}}\omega_X
\]
for every $e\geq1$.
Tensoring with $\mathcal L$ and Serre vanishing, we obtain
\[
 H^j(X,\omega_X\otimes\mathcal L)=0
 \quad(j>0).
\]
Since $X$ is Cohen--Macaulay, Serre duality yields
\[
 H^j(X,\mathcal L^{-1})
 \simeq
 H^{3-j}(X,\omega_X\otimes\mathcal L)^\vee
 =0
\]
for all $j<3$.

\medskip\noindent
\textit{Step 2.
$H^0(X,\Omega_X^{[2]}\otimes\mathcal L^{-n})=0$
for every $n\geq1$.}

This follows from Theorem~\ref{thm:BSV} (1),
applied to $\mathcal L^n$.

\medskip\noindent
\textit{Step 3.
$H^j(X,\Omega_X^{[1]}\otimes\mathcal L^{-1})=0$
for each $j\in\{0,1\}$.}

Since $X$ is globally $F$-split, we have a split
short exact sequence
\[
 0\longrightarrow\sO_X
 \xrightarrow{F}F_*\sO_X
 \longrightarrow B\Omega_X^{[1]}
 \longrightarrow0.
\]
Thus, by Step~1, we have
\[
 H^j(X,B\Omega_X^{[1]}\otimes\mathcal L^{-1})=0
\]
for all $j<3$.
By Theorem~\ref{thm:SFR}, we have the short
exact sequence
\[
 0\longrightarrow B\Omega_X^{[1]}
 \longrightarrow Z\Omega_X^{[1]}
 \xlongrightarrow{C}\Omega_X^{[1]}
 \longrightarrow0.
\]
Tensoring with $\mathcal L^{-1}$ and taking
cohomology, we obtain an isomorphism
\[
 H^j(X,Z\Omega_X^{[1]}\otimes\mathcal L^{-1})
 \xlongrightarrow[C]{\simeq}
 H^j(X,\Omega_X^{[1]}\otimes\mathcal L^{-1})
\]
for each $j\in\{0,1\}$.
Consider the short exact sequence
\[
 0\longrightarrow Z\Omega_X^{[1]}
 \longrightarrow F_*\Omega_X^{[1]}
 \xlongrightarrow{d}\im(d)
 \longrightarrow0,
\]
where $\im(d)\subseteq F_*\Omega_X^{[2]}$.
By Step~2, we have
\[
\begin{aligned}
 H^0(X,\im(d)\otimes\mathcal L^{-1})
 &\hookrightarrow
 H^0(X,F_*\Omega_X^{[2]}\otimes\mathcal L^{-1})\\
 &\simeq
 F_*H^0(X,\Omega_X^{[2]}\otimes\mathcal L^{-p})
 =0.
\end{aligned}
\]
Therefore, we obtain an injection
\[
\begin{aligned}
 H^j(X,Z\Omega_X^{[1]}\otimes\mathcal L^{-1})
 &\hookrightarrow
 H^j(X,F_*\Omega_X^{[1]}\otimes\mathcal L^{-1})\\
 &\simeq
 H^j(X,\Omega_X^{[1]}\otimes\mathcal L^{-p})
\end{aligned}
\]
for each $j\in\{0,1\}$.

Combining this injection with the above isomorphism
and iterating, we obtain an injection
\[
 H^j(X,\Omega_X^{[1]}\otimes\mathcal L^{-1})
 \longhookrightarrow
 H^j(X,\Omega_X^{[1]}\otimes\mathcal L^{-p^e})
\]
for every $e\geq1$.
Since $\Omega_X^{[1]}$ is reflexive, the right-hand
side vanishes for $e\gg0$
(see \cite[Lemma 3.5]{Sato-Takagi} for the case $j=1$).
This completes the proof.
\end{proof}

As an application, we establish the unobstructedness of deformations of singular Fano threefolds.

\begin{cor}\label{cor:unobstructedness}
Let $X$ be a normal globally $F$-split Fano threefold with only isolated complete intersection
singularities.
Then the deformations of $X$ are unobstructed and $X$ lifts to the ring $W(k)$ of Witt vectors.
\end{cor}
\begin{rem}
We remark that three-dimensional terminal singularities are isolated \cite[Corollary
2.13]{Kol13} and
three-dimensional Gorenstein terminal singularities are complete intersection
singularities \cite[Theorem 6.4]{TanakaGorensteinterminal}.
Therefore, normal globally $F$-split Gorenstein terminal Fano threefolds satisfy the assumption of the above corollary.
\end{rem}

\begin{proof}
Since $X$ has only isolated complete intersection
singularities, it is Cohen--Macaulay and Gorenstein,
and is regular in codimension two.
In particular, $X$ satisfies the assumptions of
Theorem~\ref{thm:ANV}.

To show the unobstructedness of deformations of $X$,
it suffices to show that
\[
 \Ext_X^2(\mathbb L_{X/k},\sO_X)=0
\]
(see
\cite[\href{https://stacks.math.columbia.edu/tag/08UZ}
{Tag 08UZ}]{stacks-project}).

Since $X$ has only isolated complete intersection
singularities, $\Omega_X^1$ is reflexive by
\cite[Lemma 3.11]{Sato-Takagi}.
Moreover, since $X$ is a generically smooth locally
complete intersection, the conormal map associated
with a local embedding into a smooth variety is
injective.
Thus, the natural morphism
\[
 \mathbb L_{X/k}\longrightarrow\Omega_X^1
\]
is a quasi-isomorphism
(cf.~\cite[\href{https://stacks.math.columbia.edu/tag/08SL}
{Tag 08SL}]{stacks-project}).

By Serre duality, we have
\[
\begin{aligned}
 \Ext_X^2(\mathbb L_{X/k},\sO_X)
 &\simeq\Ext_X^2(\Omega_X^{[1]},\sO_X)\\
 &\simeq
 H^1(X,\Omega_X^{[1]}\otimes\omega_X)^\vee
 =0,
\end{aligned}
\]
where the last equality follows from
Theorem~\ref{thm:ANV}, applied to the ample line
bundle $\omega_X^{-1}$.
Therefore, the deformations of $X$ are unobstructed.

The vanishing of
$\Ext_X^2(\mathbb L_{X/k},\sO_X)$ also allows us to
construct a compatible system of flat liftings
of $X$ over $W_n(k)$ for all $n\geq1$.
Moreover, by Kodaira vanishing for globally $F$-split
varieties, we have $H^2(X,\sO_X)=0$.
Hence, an ample line bundle on $X$ lifts compatibly
to these liftings
(see
\cite[\href{https://stacks.math.columbia.edu/tag/0C6R}
{Tag 0C6R}]{stacks-project}).
By Grothendieck's algebraization theorem
\cite[\href{https://stacks.math.columbia.edu/tag/089A}
{Tag 089A}]{stacks-project},
we obtain a projective lifting of $X$ over $W(k)$,
which is flat by the local criterion for flatness.
\end{proof}

\section{Counterexamples to logarithmic extension}\label{Section:Counterexamples}

In this section, we prove Theorem~\ref{Introthm:counterexample} by constructing
four explicit counterexamples to logarithmic extension,
thereby establishing the optimality of the logarithmic
extension theorems proved in Sections~\ref{section:Cartier contraction}, \ref{section:SFR}, and \ref{Section:F-injective}.

\subsection{\texorpdfstring{$F$}{F}-pure and
strongly \texorpdfstring{$F$}{F}-regular cases}

We first consider counterexamples to logarithmic extension
for $F$-pure and strongly $F$-regular singularities.

\begin{thm}\label{thm:counter F-pure}
Let $k$ be an algebraically closed field of characteristic
$p>0$. Consider the hypersurface
\[
 X_{2p-1}
 =\Spec k[t_1,\ldots,t_{p-1},x_0,\ldots,x_{p-1},z]/(\Phi),
\]
where
\[
 \Phi=(x_0-z)^p+\sum_{i=1}^{p-1}t_i(x_i-z)^p
       +z\prod_{i=0}^{p-1}x_i.
\]
Then $X_{2p-1}$ is a normal $F$-pure variety of
dimension $2p-1$ on which logarithmic extension
fails for $(p-1)$-forms.
\end{thm}

\begin{proof}
Since $\Phi$ is primitive and linear in $t_{p-1}$,
it is irreducible by Gauss's lemma.
Thus, $X_{2p-1}$ is an integral hypersurface of
dimension $2p-1$.
By the Jacobian criterion, its singular locus,
endowed with its reduced structure, is
\[
 L=V(x_0,\ldots,x_{p-1},z)\simeq\A_k^{p-1}.
\]
Since $L$ has codimension $p\geq2$ and $X_{2p-1}$
is a hypersurface, it follows from Serre's criterion
that $X_{2p-1}$ is normal.

Moreover, for every closed point $P\in L$, we have
\[
 \Phi^{p-1}
 \equiv (zx_0\cdots x_{p-1})^{p-1}
 \not\equiv0\pmod{\m_P^{[p]}},
\]
where $\m_P$ denotes the corresponding maximal ideal
of the ambient polynomial ring.
Thus, $X_{2p-1}$ is $F$-pure by Fedder's criterion
\cite[Theorem 1.12]{Fed}.

Consider the rational $(p-1)$-form
\begin{align*}
 \alpha
 &=
 \frac{z^p}{zx_0\cdots x_{p-1}}\,
 dt_1\wedge\cdots\wedge dt_{p-1}\\
 &\quad+
 \sum_{i=1}^{p-1}(-1)^{i-1}
 (t_i\,d\log x_0-d\log x_i)
 \wedge dt_1\wedge\cdots\wedge
 \widehat{dt_i}\wedge\cdots\wedge dt_{p-1}.
\end{align*}
We show that
\[
 \alpha\in H^0(X_{2p-1},\Omega_{X_{2p-1}}^{[p-1]}).
\]
Clearly, $\alpha$ is regular on
$D(zx_0\cdots x_{p-1})$.
Since the intersection of any two of
$V(z),V(x_0),\ldots,V(x_{p-1})$ has codimension
at least two in $X_{2p-1}$, every codimension-one
point of $X_{2p-1}$ is contained in at most one
of them.

At every codimension-one point contained in $V(z)$,
the form $\alpha$ is regular since
\[
 \frac{z^p}{zx_0\cdots x_{p-1}}
 =\frac{z^{p-1}}{x_0\cdots x_{p-1}}.
\]

Differentiating $\Phi=0$, we obtain
\[
 d(zx_0\cdots x_{p-1})
 +\sum_{i=1}^{p-1}(x_i-z)^p\,dt_i=0.
\]
Taking the wedge product with
$dt_1\wedge\cdots\wedge\widehat{dt_j}
\wedge\cdots\wedge dt_{p-1}$
and dividing by $zx_0\cdots x_{p-1}$, we obtain
\begin{equation}\label{eq:counter-F-pure-differential}
\begin{aligned}
 &\frac{(x_j-z)^p}{zx_0\cdots x_{p-1}}\,
 dt_1\wedge\cdots\wedge dt_{p-1}\\
 &\qquad=
 (-1)^j d\log(zx_0\cdots x_{p-1})
 \wedge dt_1\wedge\cdots\wedge
 \widehat{dt_j}\wedge\cdots\wedge dt_{p-1}
\end{aligned}
\end{equation}
for every $1\leq j\leq p-1$.
Combining this equality with $\Phi=0$, we obtain
\begin{align*}
 &\frac{z^p}{zx_0\cdots x_{p-1}}\,
 dt_1\wedge\cdots\wedge dt_{p-1}\\
 &\quad+
 \sum_{i=1}^{p-1}(-1)^{i-1}t_i\,d\log x_0
 \wedge dt_1\wedge\cdots\wedge
 \widehat{dt_i}\wedge\cdots\wedge dt_{p-1}\\
 &=
 \left(\frac{x_0^p}{zx_0\cdots x_{p-1}}+1\right)
 dt_1\wedge\cdots\wedge dt_{p-1}\\
 &\quad-
 \sum_{i=1}^{p-1}(-1)^{i-1}t_i\,
 d\log(zx_1\cdots x_{p-1})
 \wedge dt_1\wedge\cdots\wedge
 \widehat{dt_i}\wedge\cdots\wedge dt_{p-1},
\end{align*}
which is regular at every codimension-one
point contained in $V(x_0)$, since
\[
 \frac{x_0^p}{zx_0\cdots x_{p-1}}
 =\frac{x_0^{p-1}}{zx_1\cdots x_{p-1}}.
\]
Thus, $\alpha$ is regular at every codimension-one
point contained in $V(x_0)$.

For $1\leq j\leq p-1$,
\eqref{eq:counter-F-pure-differential} also yields
\begin{align*}
 &\frac{z^p}{zx_0\cdots x_{p-1}}\,
 dt_1\wedge\cdots\wedge dt_{p-1}\\
 &\quad-(-1)^{j-1}d\log x_j
 \wedge dt_1\wedge\cdots\wedge
 \widehat{dt_j}\wedge\cdots\wedge dt_{p-1}\\
 &=
 \frac{x_j^p}{zx_0\cdots x_{p-1}}\,
 dt_1\wedge\cdots\wedge dt_{p-1}\\
 &\quad+(-1)^{j-1}
 d\log\left(z\prod_{\substack{0\leq i\leq p-1\\i\neq j}}
 x_i\right)
 \wedge dt_1\wedge\cdots\wedge
 \widehat{dt_j}\wedge\cdots\wedge dt_{p-1}.
\end{align*}
The right-hand side is regular at every
codimension-one point contained in $V(x_j)$.
Thus, $\alpha$ is regular at every codimension-one
point of $X_{2p-1}$, and hence
\[
 \alpha\in H^0(X_{2p-1},\Omega_{X_{2p-1}}^{[p-1]}).
\]

Let $R$ be the coordinate ring of $X_{2p-1}$.
In the function field of $X_{2p-1}$, set
\[
 u_i\coloneqq\frac{x_i}{z}
 \quad(0\leq i\leq p-1),
 \qquad
 v'\coloneqq u_{p-1}-1,
\]
and
\[
 w_i\coloneqq\frac{u_i-1}{v'}
 =\frac{x_i-z}{x_{p-1}-z}
 \quad(0\leq i\leq p-2).
\]
In particular, we have
\[
 u_{p-1}=1+v',\qquad
 u_i=1+v'w_i\quad(0\leq i\leq p-2).
\]
Set $M\coloneqq z(x_{p-1}-z)$ and consider the ideal
\[
 \begin{aligned}
 J&\coloneqq(M,v'M,w_0M,\ldots,w_{p-2}M)\\
  &=\bigl(z(x_{p-1}-z),(x_{p-1}-z)^2,
          z(x_0-z),\ldots,z(x_{p-2}-z)\bigr)
    \subseteq R.
 \end{aligned}
\]
Let
\[
 g\colon X'_{2p-1}=\operatorname{Bl}_J X_{2p-1}
 \longrightarrow X_{2p-1}
\]
be the blow-up along $J$.
The coordinate ring of the $M$-chart is
\[
 R[J/M]=R[v',w_0,\ldots,w_{p-2}].
\]
Substituting $x_i=zu_i$ into $\Phi=0$ and dividing
by $z^p$, we obtain
\[
 (u_0-1)^p+\sum_{i=1}^{p-1}t_i(u_i-1)^p
 +zu_0\cdots u_{p-1}=0.
\]
Since $u_{p-1}-1=v'$ and $u_i-1=v'w_i$ for
$0\leq i\leq p-2$, we have
\[
 z=
 -\frac{(v')^p
 \left(w_0^p+\sum_{i=1}^{p-2}t_iw_i^p+t_{p-1}\right)}
 {u_0\cdots u_{p-1}}.
\]
Thus, on the open subset $D(u_0\cdots u_{p-1})$
of this chart, we can express $z,x_0,\ldots,x_{p-1}$
in terms of
$t_1,\ldots,t_{p-1},v',w_0,\ldots,w_{p-2}$.
Consequently, we have
\[
\begin{aligned}
 &R[v',w_0,\ldots,w_{p-2},
       (u_0\cdots u_{p-1})^{-1}]\\
 &\qquad=
 k[t_1,\ldots,t_{p-1},v',w_0,\ldots,w_{p-2},
       (u_0\cdots u_{p-1})^{-1}].
\end{aligned}
\]
Since this ring has transcendence degree $2p-1$
over $k$, the functions
\[
 t_1,\ldots,t_{p-1},v',w_0,\ldots,w_{p-2}
\]
are algebraically independent over $k$.
In particular, $D(u_0\cdots u_{p-1})$ is smooth,
with the above functions as coordinates.

Let $Y$ be the normalization of $X'_{2p-1}$ and let
$f\colon Y\to X_{2p-1}$ be the induced proper
birational morphism.
Since the above open subset is smooth, it is unchanged
by normalization.
Let $E$ be the closure in $Y$ of the prime divisor
defined by $v'=0$ on this open subset.
Along this divisor, we have
$u_0=\cdots=u_{p-1}=1$.
Thus, the above expression for $z$ gives $z=0$.
Since $x_i=zu_i$ for every $0\leq i\leq p-1$,
we obtain
\[
 x_0=\cdots=x_{p-1}=z=0.
\]
On the other hand, $t_1,\ldots,t_{p-1}$ remain
independent coordinates.
Thus, $E$ is a prime exceptional divisor dominating $L$.

Finally, we show that $f^*\alpha$ has a nonlogarithmic
pole along $E$.
Since $d\log x_i$ is logarithmic along $E$ for every
$0\leq i\leq p-1$, it suffices to consider the term
\[
 \frac{z^p}{zx_0\cdots x_{p-1}}\,
 dt_1\wedge\cdots\wedge dt_{p-1}.
\]
Since $x_i=zu_i$ for every $0\leq i\leq p-1$, we have
\begin{align*}
 &\frac{z^p}{zx_0\cdots x_{p-1}}\,
 dt_1\wedge\cdots\wedge dt_{p-1}\\
 &\qquad=
 \frac{1}{zu_0\cdots u_{p-1}}\,
 dt_1\wedge\cdots\wedge dt_{p-1}\\
 &\qquad=
 -\frac{1}
 {(v')^p
  \left(w_0^p+\sum_{i=1}^{p-2}t_iw_i^p+t_{p-1}\right)}
 dt_1\wedge\cdots\wedge dt_{p-1}.
\end{align*}
At the generic point of $E$, the function
\[
 w_0^p+\sum_{i=1}^{p-2}t_iw_i^p+t_{p-1}
\]
is a unit, and
\[
 dt_1,\ldots,dt_{p-1},\quad
 dw_0,\ldots,dw_{p-2},\quad\frac{dv'}{v'}
\]
form a basis of logarithmic one-forms.
Thus, the coefficient of
$dt_1\wedge\cdots\wedge dt_{p-1}$
in the above expression has valuation $-p$.
Since the remaining terms of $f^*\alpha$ are
logarithmic along $E$, they cannot cancel this pole.
Consequently, $f^*\alpha$ does not extend
logarithmically across $E$, as desired.
\end{proof}

\begin{thm}\label{thm:counter SFR}
Let $k$ be an algebraically closed field of characteristic
$p>0$. Consider the hypersurface
\[
 X_{2p}
 =\Spec k[t_1,\ldots,t_{p-1},s,x_0,\ldots,x_{p-1},z]/(\Phi),
\]
where
\[
 \Phi=(x_0-z)^p+\sum_{i=1}^{p-1}t_i(x_i-z)^p
 +zx_0\cdots x_{p-1}+s^{p(p+1)+1}.
\]
Then $X_{2p}$ is a normal strongly $F$-regular variety
of dimension $2p$ on which logarithmic extension
fails for $p$-forms.
\end{thm}

\begin{proof}
As in the proof of Theorem~\ref{thm:counter F-pure},
$\Phi$ is primitive and linear in $t_{p-1}$,
and hence is irreducible by Gauss's lemma.
By the Jacobian criterion and Serre's criterion,
$X_{2p}$ is a normal variety of dimension $2p$
whose singular locus, endowed with its reduced
structure, is
\[
 L=V(s,x_0,\ldots,x_{p-1},z)
 \simeq\A_k^{p-1}.
\]
In particular, $D(s)$ is regular.
Moreover, for every closed point $P\in L$, we have
\[
 s\Phi^{p-1}
 \equiv s(zx_0\cdots x_{p-1})^{p-1}
 \not\equiv0\pmod{\m_P^{[p]}},
\]
where $\m_P$ denotes the corresponding maximal ideal
of the ambient polynomial ring.
Thus, $X_{2p}$ is strongly $F$-regular by
Glassbrenner's criterion
\cite[Theorem 4.1]{Glassbrenner}.

Consider the rational $p$-form
\begin{align*}
 \beta
 &=
 \frac{z^p}{zx_0\cdots x_{p-1}}\,
 dt_1\wedge\cdots\wedge dt_{p-1}\wedge ds\\
 &\quad+
 \sum_{i=1}^{p-1}(-1)^{i-1}
 (t_i\,d\log x_0-d\log x_i)
 \wedge dt_1\wedge\cdots\wedge
 \widehat{dt_i}\wedge\cdots\wedge dt_{p-1}
 \wedge ds\\
 &\quad+
 (-1)^{p-1}s\,d\log x_0
 \wedge dt_1\wedge\cdots\wedge dt_{p-1},
\end{align*}
which is regular on $D(zx_0\cdots x_{p-1})$.
As in the proof of Theorem~\ref{thm:counter F-pure},
every codimension-one point of $X_{2p}$ is contained
in at most one of $V(z),V(x_0),\ldots,V(x_{p-1})$.
The same argument as in that proof shows that
$\beta$ is regular at every codimension-one point
contained in $V(z)$ or $V(x_j)$ for
$1\leq j\leq p-1$.

It remains to consider the codimension-one points
contained in $V(x_0)$.
Differentiating $\Phi=0$, we obtain
\[
 d(zx_0\cdots x_{p-1})
 +\sum_{i=1}^{p-1}(x_i-z)^p\,dt_i
 +s^{p(p+1)}ds=0.
\]
Taking the wedge product with
$dt_1\wedge\cdots\wedge dt_{p-1}$,
we obtain
\[
 \frac{s^{p(p+1)+1}}{zx_0\cdots x_{p-1}}\,
 dt_1\wedge\cdots\wedge dt_{p-1}\wedge ds
 =
 (-1)^ps\,d\log(zx_0\cdots x_{p-1})
 \wedge dt_1\wedge\cdots\wedge dt_{p-1}.
\]
Consequently,
\begin{align*}
 &\frac{s^{p(p+1)+1}}{zx_0\cdots x_{p-1}}\,
 dt_1\wedge\cdots\wedge dt_{p-1}\wedge ds\\
 &\quad+
 (-1)^{p-1}s\,d\log x_0
 \wedge dt_1\wedge\cdots\wedge dt_{p-1}\\
 &=
 (-1)^ps\,d\log(zx_1\cdots x_{p-1})
 \wedge dt_1\wedge\cdots\wedge dt_{p-1},
\end{align*}
which is regular at every codimension-one point
contained in $V(x_0)$.
Thus, the computation in the proof of
Theorem~\ref{thm:counter F-pure}, together with
the above identity, shows that $\beta$ is also
regular at such points.
Consequently,
\[
 \beta\in H^0(X_{2p},\Omega_{X_{2p}}^{[p]}).
\]

Let $R$ be the coordinate ring of $X_{2p}$.
In the function field of $X_{2p}$, set
\[
 Z\coloneqq\frac{z}{s^p},\qquad
 U_i\coloneqq\frac{x_i-z}{s^{p+1}}
 \quad(0\leq i\leq p-1).
\]
Set $M\coloneqq s^{p+1}$ and consider the ideal
\[
 \begin{aligned}
 J&\coloneqq(M,ZM,U_0M,\ldots,U_{p-1}M)\\
  &=(s^{p+1},sz,x_0-z,\ldots,x_{p-1}-z)
    \subseteq R.
 \end{aligned}
\]
Let
\[
 g\colon X'_{2p}=\operatorname{Bl}_J X_{2p}
 \longrightarrow X_{2p}
\]
be the blow-up along $J$.
The coordinate ring of the $M$-chart is
\[
 R[J/M]=R[Z,U_0,\ldots,U_{p-1}].
\]
In particular, $Z,U_0,\ldots,U_{p-1}$ are regular
functions on this chart and satisfy
\[
 z=s^pZ,\qquad
 x_i=s^p(Z+sU_i)\quad(0\leq i\leq p-1).
\]

Substituting these equalities into $\Phi=0$
and dividing by $s^{p(p+1)}$, we obtain
\begin{equation}\label{eq:allp-chart}
 \Psi\coloneqq
 U_0^p+\sum_{i=1}^{p-1}t_iU_i^p
 +Z(Z+sU_0)\cdots(Z+sU_{p-1})+s=0.
\end{equation}
Consequently, the coordinate ring of the $M$-chart is
\[
 R[Z,U_0,\ldots,U_{p-1}]
 \simeq
 \frac{k[t_1,\ldots,t_{p-1},s,Z,U_0,\ldots,U_{p-1}]}
 {(\Psi)}.
\]
Indeed, the natural map
\[
 \frac{k[t_1,\ldots,t_{p-1},s,Z,U_0,\ldots,U_{p-1}]}
 {(\Psi)}
 \longrightarrow R[Z,U_0,\ldots,U_{p-1}]
\]
is surjective and becomes an isomorphism after
inverting $s$.
Since $s$ does not divide $\Psi$, multiplication
by $s$ is injective on the source of this map.
Hence, the map is also injective.

On this chart, the closed subscheme defined by $s=0$
is given by
\[
 U_0^p+\sum_{i=1}^{p-1}t_iU_i^p+Z^{p+1}=0.
\]
Since this polynomial is primitive and linear in
$t_{p-1}$, it is irreducible by Gauss's lemma.
Thus, $s=0$ defines a prime divisor on this chart.

Moreover,
\[
 \frac{\partial\Psi}{\partial Z}
 \equiv Z^p\pmod{s}.
\]
Since $Z$ is a unit at the generic point of the
divisor defined by $s=0$, the chart is smooth
at that point.

Let $Y$ be the normalization of $X'_{2p}$ and let
$f\colon Y\to X_{2p}$ be the induced proper birational
morphism.
Since the above chart is smooth at the generic point
of the divisor defined by $s=0$, it is unchanged
by normalization in a neighborhood of that point.
Let $E$ be the closure in $Y$ of this prime divisor.
Since
\[
 z=s^pZ,\qquad x_i=s^p(Z+sU_i)
 \quad(0\leq i\leq p-1),
\]
along $E$ we have
\[
 s=x_0=\cdots=x_{p-1}=z=0.
\]
Thus, $E$ is a prime exceptional divisor of $f$.

Finally, we show that $f^*\beta$ has a nonlogarithmic
pole along $E$.
Since $d\log x_i$ is logarithmic along $E$ for every
$0\leq i\leq p-1$, it suffices to consider the term
\[
 \frac{z^p}{zx_0\cdots x_{p-1}}\,
 dt_1\wedge\cdots\wedge dt_{p-1}\wedge ds.
\]
We have
\begin{align*}
 &\frac{z^p}{zx_0\cdots x_{p-1}}\,
 dt_1\wedge\cdots\wedge dt_{p-1}\wedge ds\\
 &\qquad=
 \frac{Z^{p-1}}
 {s^{p-1}(Z+sU_0)\cdots(Z+sU_{p-1})}
 dt_1\wedge\cdots\wedge dt_{p-1}\wedge\frac{ds}{s}.
\end{align*}
At the generic point of $E$, the functions $Z$ and
$Z+sU_i$ are units, and, since
$\partial\Psi/\partial Z$ is a unit there,
\[
 dt_1,\ldots,dt_{p-1},\quad
 dU_0,\ldots,dU_{p-1},\quad\frac{ds}{s}
\]
form a basis of logarithmic one-forms.
Thus, the coefficient of
\[
 dt_1\wedge\cdots\wedge dt_{p-1}\wedge\frac{ds}{s}
\]
in the above expression has valuation $1-p<0$.
Since the remaining terms of $f^*\beta$ are logarithmic
along $E$, they cannot cancel this pole.
Consequently, $f^*\beta$ does not extend
logarithmically across $E$, as desired.
\end{proof}

\subsection{\texorpdfstring{$F$}{F}-rational cases}

We next present two counterexamples to logarithmic extension
for $F$-rational singularities.
In both examples, the dimension need not grow with the
characteristic $p$.
We first construct an $F$-rational threefold whose singular
locus has codimension two and on which logarithmic
extension fails for both one-forms and two-forms.

\begin{thm}\label{thm:couner F-ratinal 1}
Let $k$ be an algebraically closed field of characteristic
$p>0$. Set
\[
 N\coloneqq 2p+1,\qquad n\coloneqq(p-1)N-p,
\]
and
\[
 A\coloneqq k[t,x,y,z]/(z^p+tx^p+y^N).
\]
Let $\mu_n$ act on $\Spec A$ by fixing $t$ and acting
on $x,y,z$ with weights $1,p-1,1$, respectively.
Then
\[
 X\coloneqq\Spec(A^{\mu_n})
\]
is an $F$-rational threefold on which logarithmic
extension fails for both one-forms and two-forms.
Moreover, the singular locus of $X$ has codimension two.
\end{thm}

\begin{proof}
Since $tx^p+y^N$ is not a $p$-th power in $k(t,x,y)$,
the defining polynomial of $A$ is irreducible.
By the Jacobian criterion and Serre's criterion,
$\Spec A$ is a normal threefold whose singular locus,
endowed with its reduced structure, is
\[
 V(x,y,z)\simeq\A_k^1.
\]

Since $(p-1)N=n+p$, the defining polynomial is
$\mu_n$-semi-invariant, and hence the action is
well-defined.
Moreover, we have $p\nmid n$ and $\gcd(n,p-1)=1$.

Set $R\coloneqq A^{\mu_n}$ and let
\[
 \pi\colon\Spec A\longrightarrow X
\]
be the quotient morphism.
Since $A$ is normal, so is $R$.
Let $L$ be the reduced image of $V(x,y,z)$ under $\pi$.
Since $t$ is invariant, we have $L\simeq\A_k^1$.
Since the action is free outside $V(x,y,z)$ and
$p\nmid n$, the restriction
\[
 \pi\colon\Spec A\setminus V(x,y,z)
 \longrightarrow X\setminus L
\]
is a finite \'etale $\mu_n$-torsor.
In particular, $X\setminus L$ is smooth.

We show that $X$ is $F$-rational.
We equip $A$ with the positive grading given by
\[
 \deg x=\deg y=p,\qquad
 \deg z=N,\qquad
 \deg t=p(N-p).
\]
Since the defining polynomial is homogeneous of
degree $pN$ and the action of $\mu_n$ preserves
the grading, this induces a positive grading on $R$.

Since $A$ is a free $k[t,x,y]$-module with basis
\[
 1,z,\ldots,z^{p-1},
\]
it is a free $k[t,x^n,y^n]$-module with basis
\[
 \{x^ay^bz^c\mid 0\leq a,b<n,\ 0\leq c<p\}.
\]
Taking the $\mu_n$-invariant elements, we see that
$R$ is a free $k[t,x^n,y^n]$-module with basis
\begin{equation}\label{eq:threefold-all-p-basis}
 \left\{
 x^ay^bz^c
 \ \middle|\
 \begin{array}{l}
 0\leq a,b<n,\quad 0\leq c<p,\\
 a+(p-1)b+c\equiv0\pmod n
 \end{array}
 \right\}.
\end{equation}
In particular, $R$ is Cohen--Macaulay and
$t,x^n,y^n$ form a homogeneous system of parameters
of $R$.

Set $I\coloneqq(t,x^n,y^n)R$.
By \cite[Section~4]{SinghWatanabe}, it suffices
to show that $I$ is tightly closed.

Since $z^p=-tx^p-y^N$, the Frobenius map on $R$
factors through $k[t,x,y]$.
By persistence of tight closure and the regularity
of $k[t,x,y]$, we obtain
\[
 F(I^*)
 \subseteq
 \bigl((t^p,x^{np},y^{np})k[t,x,y]\bigr)^*
 =(t^p,x^{np},y^{np})k[t,x,y].
\]
Thus, it suffices to show that the induced map
\begin{equation}\label{eq:threefold-all-p-map}
 R/I\longrightarrow k[t,x,y]/(t^p,x^{np},y^{np}),
 \qquad
 \overline{u}\longmapsto\overline{u^p},
\end{equation}
is injective.

By \eqref{eq:threefold-all-p-basis}, the monomials
\[
 x^ay^bz^c,\qquad
 \begin{array}{l}
 0\leq a,b<n,\quad 0\leq c<p,\\
 a+(p-1)b+c\equiv0\pmod n
 \end{array}
\]
form a $k$-basis of $R/I$.
For each such monomial, we have
\begin{align*}
 (x^ay^bz^c)^p
 &=x^{pa}y^{pb}(-tx^p-y^N)^c\\
 &=(-1)^c\sum_{j=0}^c\binom{c}{j}
 t^{c-j}x^{p(a+c-j)}y^{pb+Nj}.
\end{align*}
Since $c<p$, all the binomial coefficients
$\binom{c}{j}$ are nonzero in $k$.

We first show that
\[
 (x^ay^bz^c)^p
 \notin(t^p,x^{np},y^{np})k[t,x,y].
\]
Set
\[
 j\coloneqq\max\{0,a+c-(n-1)\}.
\]
Then $0\leq j\leq c$, $c-j<p$, and
$a+c-j<n$.
Thus, it suffices to show that
\[
 pb+Nj<pn.
\]
If $j=0$, this follows from $b<n$.

Suppose that $j>0$.
Since $a+c=n-1+j$ and
$a+(p-1)b+c\equiv0\pmod n$, we have
\[
 (p-1)b\equiv-(j-1)\pmod n.
\]
Since $(p-1)(N-1)=n+1$, we obtain
\[
 b\equiv-(j-1)(N-1)\pmod n.
\]
If $j=1$, then $b=0$, and hence
\[
 pb+Nj=N<pn.
\]

Suppose that $2\leq j\leq p-1$.
In particular, we have $p\geq3$.
Since
\[
 0<(j-1)(N-1)
 \leq(p-2)(N-1)
 =n-(N-2)<n,
\]
we obtain
\[
 n-b=(j-1)(N-1).
\]
Consequently,
\begin{align*}
 pn-(pb+Nj)
 &=p(j-1)(N-1)-Nj\\
 &=(j-1)n-N\\
 &\geq n-N>0.
\end{align*}
Here, the last inequality follows from
\[
 n-N=(p-2)N-p>0.
\]
Thus, in every case, the monomial
\[
 t^{c-j}x^{p(a+c-j)}y^{pb+Nj}
\]
is nonzero modulo $(t^p,x^{np},y^{np})$.
In particular, the image of every basis element
under \eqref{eq:threefold-all-p-map} is nonzero.

Next, we show that these images are linearly
independent over $k$.
Note that the exponent $pb+Nj$ of $y$ determines
$j$ modulo $p$, since $N\equiv1\pmod p$.
Since $0\leq j<p$, it determines $j$, and hence $b$.
Moreover, the exponent $c-j$ of $t$ determines $c$,
and the exponent $p(a+c-j)$ of $x$ determines $a$.
Thus, no monomial appearing in the expansion of
$(x^ay^bz^c)^p$ appears in the expansion of
$(x^{a'}y^{b'}z^{c'})^p$ for a distinct basis element
$x^{a'}y^{b'}z^{c'}$.

Since Frobenius on $k$ is injective, it follows
that \eqref{eq:threefold-all-p-map} is injective.
Therefore, $I^*=I$, and hence $X$ is $F$-rational.

Consider the rational one-form and two-form
\[
 \beta\coloneqq\frac{dy}{x^{p-1}},
 \qquad
 \omega\coloneqq\frac{dx\wedge dy}{x^p}
\]
on $\Spec A$.
We first show that they descend to reflexive
differential forms on $X$.

Differentiating the defining equation of $A$,
we obtain
\[
 x^p\,dt+y^{N-1}\,dy=0.
\]
In particular, we have
\[
 \beta=\frac{dy}{x^{p-1}}
 =-\frac{x}{y^{N-1}}\,dt.
\]
Thus, $\beta$ is regular on
\[
 D(x)\cup D(y)=\Spec A\setminus V(x,y,z).
\]
Moreover, since
\[
 d\beta
 =(1-p)\frac{dx\wedge dy}{x^p}
 =\frac{dx\wedge dy}{x^p}
 =\omega,
\]
the form $\omega$ is also regular on
$\Spec A\setminus V(x,y,z)$.

Since $dy$ and $x^{p-1}$ have the same
$\mu_n$-weight, $\beta$ is $\mu_n$-invariant,
and hence so is $\omega$.
Since
\[
 \pi\colon\Spec A\setminus V(x,y,z)
 \longrightarrow X\setminus L
\]
is a finite \'etale $\mu_n$-torsor, these invariant
forms descend to regular differential forms on
$X\setminus L$.
Since $L$ has codimension two in $X$, we obtain
\[
 \beta\in H^0(X,\Omega_X^{[1]}),
 \qquad
 \omega\in H^0(X,\Omega_X^{[2]}),
\]
where we use the same notation for the descended
forms.

In the function field of $X$, set
\[
 s\coloneqq\frac{x^{p-1}}{y},
 \qquad
 v\coloneqq\frac{z}{x}.
\]
Consider the ideal
\[
 J\coloneqq(x^{n-p+1}y,x^n,x^{n-p}yz)R.
\]
Note that all the generators of $J$ are
$\mu_n$-invariant.
Let
\[
 g\colon X'=\operatorname{Bl}_J X\longrightarrow X
\]
be the blow-up along $J$.
The coordinate ring of the $x^{n-p+1}y$-chart is
\[
 R\left[
 \frac{x^n}{x^{n-p+1}y},
 \frac{x^{n-p}yz}{x^{n-p+1}y}
 \right]
 =R[s,v].
\]

Substituting $y=x^{p-1}/s$ and $z=vx$ into
\[
 z^p+tx^p+y^N=0
\]
and dividing by $x^p$, we obtain
\[
 v^p+t+\frac{x^{(p-1)N-p}}{s^N}=0.
\]
Since $(p-1)N-p=n$, we obtain
\begin{equation}\label{eq:threefold-all-p-chart}
 x^n=-s^N(t+v^p).
\end{equation}

We claim that
\[
 R[s,v]=k[t,s,v].
\]
It suffices to show that
\[
 R[s,v]\subseteq k[t,s,v],
\]
since the opposite inclusion is clear.

For every $\mu_n$-invariant monomial
$x^ay^bz^c$ with $a,b,c\geq0$, we have
\[
 a+(p-1)b+c=n\ell
\]
for some integer $\ell\geq0$.
By \eqref{eq:threefold-all-p-chart}, we obtain
\begin{align*}
 x^ay^bz^c
 &=v^cs^{-b}x^{a+(p-1)b+c}\\
 &=v^cs^{-b}(x^n)^\ell\\
 &=(-1)^\ell v^cs^{N\ell-b}(t+v^p)^\ell.
\end{align*}
Moreover, since $(p-1)N=n+p$, we have
\[
 N\ell-b
 =\frac{N(a+c)+pb}{n}\geq0.
\]
Thus, every $\mu_n$-invariant monomial in $x,y,z$
belongs to $k[t,s,v]$.
Since these monomials generate $R$ as a $k[t]$-module,
we obtain
\[
 R[s,v]\subseteq k[t,s,v],
\]
as desired.

Since this ring has transcendence degree three over
$k$, the functions $t,s,v$ are algebraically independent.
In particular, the $x^{n-p+1}y$-chart is smooth.

Let $Y$ be the normalization of $X'$ and let
$f\colon Y\to X$ be the induced proper birational
morphism.
Since the above chart is smooth, it is unchanged
by normalization.
Let $E$ be the closure in $Y$ of the prime divisor
defined by $s=0$ on this chart.
Note that
\[
 N\ell-b=\frac{N(a+c)+pb}{n}>0
\]
whenever $a+b+c>0$.
Thus, every $\mu_n$-invariant monomial of positive
total degree in $x,y,z$ vanishes along $E$.
On the other hand, $t$ remains an independent
coordinate.
Consequently, $E$ is a prime exceptional divisor
dominating $L$.

Finally, we show that $f^*\beta$ and $f^*\omega$
have nonlogarithmic poles along $E$.
Since $(p-1)(N-1)=n+1$, we obtain
\[
 \frac{y^{N-1}}{x}
 =\frac{x^{(p-1)(N-1)-1}}{s^{N-1}}
 =\frac{x^n}{s^{N-1}}
 =-s(t+v^p).
\]
Thus, we have
\[
 f^*\beta
 =-\frac{x}{y^{N-1}}\,dt
 =\frac{1}{s(t+v^p)}\,dt.
\]
Moreover, since $d(t+v^p)=dt$, we obtain
\begin{align*}
 f^*\omega
 =d(f^*\beta)&=d\left(\frac{1}{s(t+v^p)}\right)\wedge dt\\
 &=-\frac{1}{s^2(t+v^p)}\,ds\wedge dt\\
 &=-\frac{1}{s(t+v^p)}\,\frac{ds}{s}\wedge dt.
\end{align*}
At the generic point of $E$, the function $t+v^p$
is a unit, and
\[
 dt,\quad dv,\quad\frac{ds}{s}
\]
form a basis of logarithmic one-forms.
Thus, the coefficient of $dt$ in $f^*\beta$ and
that of $(ds/s)\wedge dt$ in $f^*\omega$ both
have valuation $-1$.
Consequently, neither $f^*\beta$ nor $f^*\omega$
extends logarithmically across $E$.
\end{proof}

The following example concerns an isolated $F$-rational
singularity of dimension three.
Although logarithmic extension for one-forms holds in
this case by Theorem~\ref{thm:F-rat isolated} or Theorem~\ref{Introthm:surface}, we show that logarithmic
extension for two-forms may fail.

\begin{thm}\label{thm:couner F-ratinal 2}
Let $k$ be an algebraically closed field of characteristic
$p>0$. Set
\[
 M\coloneqq p^2-p+1,\qquad
 q\coloneqq p(p-1)^2,\qquad
 h\coloneqq 1+(p-1)^2,
\]
and
\[
 n\coloneqq(p^2-1)q-1,\qquad
 A\coloneqq k[x,y,w,z]/(z^p-x^py-y^{p^2}w-xw^M).
\]
Let $\mu_n$ act on $\Spec A$ with weights
$1,q,p-1,h$ on $x,y,w,z$, respectively.
Then
\[
 X\coloneqq\Spec(A^{\mu_n})
\]
is an $F$-rational threefold with an isolated
singularity on which logarithmic extension fails
for two-forms.
\end{thm}

\begin{proof}
Since $x^py+y^{p^2}w+xw^M$ is not a $p$-th power
in $k(x,y,w)$, the defining polynomial of $A$
is irreducible.
By the Jacobian criterion and Serre's criterion,
$\Spec A$ is a normal threefold whose singular
locus consists of the origin.

Note that
\[
 ph=p+q=1+(p-1)M
 \quad\text{and}\quad
 p^2q+(p-1)=n+p+q.
\]
Thus, the defining polynomial is $\mu_n$-semi-invariant,
and hence the action is well-defined.

Set $R\coloneqq A^{\mu_n}$ and let
\[
 \pi\colon\Spec A\longrightarrow X
\]
be the quotient morphism.
Since $A$ is normal, so is $R$.
Let $o\in X$ be the image of the origin.
Since $p\nmid n$ and
$\gcd(n,q)=\gcd(n,p-1)=1$, and since at least one
of $x,y,w$ is nonzero away from the origin,
the $\mu_n$-action is free outside the origin.
In particular, the restriction
\[
 \pi\colon\Spec A\setminus\{0\}
 \longrightarrow X\setminus\{o\}
\]
is a finite \'etale $\mu_n$-torsor.
Thus, $X\setminus\{o\}$ is smooth.

We show that $X$ is $F$-rational.
We equip $A$ with the positive grading given by
\[
 \deg x=p^2,\qquad
 \deg y=\deg w=p,\qquad
 \deg z=p^2+1.
\]
Since the defining polynomial is homogeneous of
degree $p(p^2+1)$ and the action of $\mu_n$
preserves the grading, this induces a positive
grading on $R$.

As in the proof of Theorem~\ref{thm:couner F-ratinal 1},
$R$ is a free $k[x^n,y^n,w^n]$-module with basis
\begin{equation}\label{eq:isolated-all-p-basis}
 \left\{
 x^iy^jw^\ell z^m
 \ \middle|\
 \begin{array}{l}
 0\leq i,j,\ell<n,\quad 0\leq m<p,\\
 i+qj+(p-1)\ell+hm\equiv0\pmod n
 \end{array}
 \right\}.
\end{equation}
In particular, $R$ is Cohen--Macaulay and
$x^n,y^n,w^n$ form a homogeneous system of
parameters of $R$.

Set $I\coloneqq(x^n,y^n,w^n)R$.
Since
\[
 z^p=x^py+y^{p^2}w+xw^M,
\]
the Frobenius map on $R$ factors through $k[x,y,w]$.
Thus, by the same argument as in the proof of
Theorem~\ref{thm:couner F-ratinal 1}, it suffices
to show that the induced map
\begin{equation}\label{eq:isolated-all-p-map}
 R/I\longrightarrow
 k[x,y,w]/(x^{np},y^{np},w^{np}),
 \qquad
 \overline{f}\longmapsto\overline{f^p},
\end{equation}
is injective.

For each basis element $x^iy^jw^\ell z^m$ of $R/I$,
we have
\begin{align*}
 (x^iy^jw^\ell z^m)^p&=
 x^{pi}y^{pj}w^{p\ell}
 (x^py+y^{p^2}w+xw^M)^m\\
 &=
 \sum_{\substack{a,b,c\geq0\\a+b+c=m}}
 \binom{m}{a,b,c}
 x^{pi+pa+c}y^{pj+a+p^2b}w^{p\ell+b+Mc}.
\end{align*}
Since $m<p$, all the multinomial coefficients
$\binom{m}{a,b,c}$ are nonzero in $k$.

First, we note that the exponents of $x,y,w$
in each monomial appearing in the above expansion
determine all of $i,j,\ell,m,a,b,c$.
Indeed, since $M\equiv1\pmod p$, these exponents
determine $c,a,b+c$ modulo $p$, respectively.
Since $0\leq a,b,c<p$, they determine $a,b,c$,
and hence $m$.
Moreover, the exponents of $x,y,w$ determine
$i,j,\ell$, respectively.
Thus, all the monomials appearing in the expansion
of $(x^iy^jw^\ell z^m)^p$ are distinct, and no such
monomial appears in the expansion of the $p$-th
power of a distinct basis element of $R/I$.

It therefore suffices to show that the image of
every basis element under
\eqref{eq:isolated-all-p-map} is nonzero.
The case $m=0$ is immediate, so we may assume
that $1\leq m<p$.

We claim that at least one of the monomials
\[x^{p(i+m)}y^{pj+m}w^{p\ell},\qquad
 x^{pi}y^{p(j+pm)}w^{p\ell+m},\qquad
 x^{pi+m}y^{pj}w^{p\ell+Mm}
\]
appearing in the above expansion is nonzero modulo
$(x^{np},y^{np},w^{np})$.
Suppose otherwise.
Then we have
\[
 i+m\geq n,\qquad
 j+pm\geq n,\qquad
 p\ell+Mm\geq pn.
\]
Set $i'\coloneqq n-i$, $j'\coloneqq n-j$, and
$\ell'\coloneqq n-\ell$.
We obtain
\[
 1\leq i'\leq m,\qquad
 1\leq j'\leq pm,\qquad
 1\leq\ell'\leq\frac{Mm}{p}.
\]
By the invariance of $x^iy^jw^\ell z^m$, we have
\[
 i'+qj'+(p-1)\ell'-hm\equiv0\pmod n.
\]
Since
\[
 q-h(p-1)=(p-1)(p-2)\geq0,
\]
we have $q\geq hm$, and hence
\[
 i'+qj'+(p-1)\ell'-hm>0.
\]
On the other hand, since $1+(p-1)M=ph$, we obtain
\begin{align*}
 i'+qj'+(p-1)\ell'-hm&\leq
 m+pqm+\frac{(p-1)Mm}{p}-hm\\
 &=
 m\left(pq+1-\frac{1}{p}\right)\\
 &\leq p(p-1)q+\frac{(p-1)^2}{p}\\
 &<p(p-1)q+p-1\\
 &\leq n.
\end{align*}
Here, the last inequality follows from
\[
 n-\bigl(p(p-1)q+p-1\bigr)
 =p\bigl((p-1)^3-1\bigr)\geq0.
\]
This contradicts the above congruence.
Thus, the claim holds, and hence the image of every
basis element under \eqref{eq:isolated-all-p-map}
is nonzero.

Since Frobenius on $k$ is injective, it follows
from the above argument that
\eqref{eq:isolated-all-p-map} is injective.
Therefore, $I^*=I$, and hence $X$ is $F$-rational.

Differentiating the defining equation of $A$,
we obtain
\[
 x^p\,dy+w^M\,dx
 +(y^{p^2}+xw^{M-1})\,dw=0.
\]
Thus, we have a rational two-form
\[
 \alpha
 \coloneqq\frac{dx\wedge dw}{x^p}
 =-\frac{dy\wedge dw}{w^M}
 =-\frac{dx\wedge dy}{y^{p^2}+xw^{M-1}}.
\]
Since
\[
 \Spec A\setminus\{0\}
 =D(x)\cup D(w)\cup D(y^{p^2}+xw^{M-1}),
\]
the form $\alpha$ is regular away from the origin.
Moreover, since $dx\wedge dw$ and $x^p$ have
the same $\mu_n$-weight, $\alpha$ is $\mu_n$-invariant.
Thus, as in the proof of
Theorem~\ref{thm:couner F-ratinal 1},
it descends to a reflexive two-form
\[
 \alpha\in H^0(X,\Omega_X^{[2]}).
\]

Consider the ideal
\[
 J\coloneqq(w^{pn},x^n,y^nw^{(p-1)n})R.
\]
Note that all the generators of $J$ are
$\mu_n$-invariant.
Let
\[
 g\colon X'=\operatorname{Bl}_J X\longrightarrow X
\]
be the blow-up along $J$.
The coordinate ring of the $w^{pn}$-chart is
\[
 R\left[
 \frac{x^n}{w^{pn}},
 \frac{y^n}{w^n}
 \right].
\]

In the function field of $\Spec A$, set
\[
 a\coloneqq\frac{x}{w^p},
 \qquad
 b\coloneqq\frac{y}{w},
 \qquad
 u\coloneqq\frac{z}{w^p}.
\]
Substituting
\[
 x=w^pa,\qquad y=wb,\qquad z=w^pu
\]
into the defining equation of $A$ and dividing
by $w^{p^2}$, we obtain
\[
 u^p=w(a^pb+b^{p^2}+a).
\]
Thus,
\begin{equation}\label{eq:isolated-all-p-w}
 w=\frac{u^p}{a^pb+b^{p^2}+a}.
\end{equation}
In particular, we can express $x,y,w,z$ in terms
of $u,a,b$, and hence
\[
 \operatorname{Frac}A=k(u,a,b).
\]
Since $\dim A=3$, the functions $u,a,b$ are
algebraically independent over $k$.

Consider the discrete valuation ring
\[
 V\coloneqq k[u,a,b]_{(u)}
 \subseteq\operatorname{Frac}A.
\]
Since $a^pb+b^{p^2}+a$ is a unit in $V$,
it follows from \eqref{eq:isolated-all-p-w} that
\[
 w,\quad x=w^pa,\quad y=wb,\quad z=w^pu
\]
belong to the maximal ideal of $V$.
In particular, we have
\[
 R[a^n,b^n]\subseteq V.
\]
Note that $R[a^n,b^n]$ is precisely the coordinate
ring of the $w^{pn}$-chart of $X'$.

Let $Y$ be the normalization of $X'$ and let
$f\colon Y\to X$ be the induced proper birational
morphism.
Since $V$ is integrally closed, we have an inclusion
\[
 \overline{R[a^n,b^n]}\subseteq V,
\]
where $\overline{R[a^n,b^n]}$ denotes the integral
closure of $R[a^n,b^n]$ in $\operatorname{Frac}R$.
This inclusion induces a morphism
$\Spec V\to Y$.

Let $\xi\in Y$ be the image of the closed point
of $\Spec V$.
Since the residue field of $V$ is $k(a,b)$,
we have
\[
 k(a^n,b^n)\subseteq\kappa(\xi)\subseteq k(a,b).
\]
In particular, $\kappa(\xi)$ has transcendence
degree two over $k$.
Since $\dim Y=3$, the closure $E$ of $\{\xi\}$ in $Y$
is a prime divisor.
Moreover, since $x,y,w,z$ belong to the maximal ideal
of $V$, every invariant monomial of positive total
degree in $x,y,w,z$ vanishes at $\xi$.
Thus, $E$ is a prime exceptional divisor over $o$.

Finally, we show that $f^*\alpha$ has a
nonlogarithmic pole along $E$.
We first compute the pullback of $\alpha$ to
$\Spec V$.
Since $x=w^pa$, we have
\[
 dx=w^p\,da.
\]
Moreover, differentiating
\[
 u^p=w(a^pb+b^{p^2}+a),
\]
we obtain
\[
 (a^pb+b^{p^2}+a)\,dw
 +w(a^p\,db+da)=0.
\]
Thus, we have
\[
 dw=-\frac{w(a^p\,db+da)}{a^pb+b^{p^2}+a}.
\]
Consequently, we obtain
\begin{align*}
 \alpha
 &=\frac{w^{p-p^2}}{a^p}\,da\wedge dw\\
 &=-\frac{w^{p-p^2+1}}
 {a^pb+b^{p^2}+a}\,da\wedge db\\
 &=-\frac{(a^pb+b^{p^2}+a)^{p^2-p-2}}
 {u^{p(p^2-p-1)}}\,da\wedge db.
\end{align*}
Since $a^pb+b^{p^2}+a$ is a unit in $V$ and
\[
 da,\quad db,\quad\frac{du}{u}
\]
form a basis of logarithmic one-forms over $V$,
the coefficient of $da\wedge db$ in the above
expression has valuation
\[
 -p(p^2-p-1)<0.
\]

The induced local homomorphism of discrete valuation
rings $\sO_{Y,\xi}\longrightarrow V$ sends a local
equation of $E$ to a unit times a positive power of $u$.
Hence logarithmic differential forms along $E$
pull back to logarithmic differential forms along
$u=0$.
The above computation therefore shows that
$f^*\alpha$ does not extend logarithmically across $E$.
\end{proof}

\subsection{Proof of Theorem~\ref{Introthm:counterexample}}

By taking products of the above counterexamples with
affine spaces $\mathbb A^n$, we obtain counterexamples
in arbitrarily high dimensions.

\begin{lem}\label{lem:log-extension-product}
Let $f\colon Y\to X$ be a proper birational morphism
between normal varieties, and let $E$ be the reduced
exceptional divisor of $f$.
For $n\geq 0$, set
\[
    X'\coloneqq X\times_k\mathbb{A}^n_k,\quad
    Y'\coloneqq Y\times_k\mathbb{A}^n_k,\quad
    E'\coloneqq E\times_k\mathbb{A}^n_k,
\]
and let
$f'\coloneqq f\times\id_{\mathbb{A}^n_k}\colon Y'\to X'$.
Then, for every $0\leq r\leq\dim X'$, the following
conditions are equivalent:
\begin{enumerate}
    \item The natural inclusion
    \[
        f'_*\Omega_{Y'}^{[r]}(\log E')
        \longhookrightarrow \Omega_{X'}^{[r]}
    \]
    is an isomorphism.

    \item The natural inclusion
    \[
        f_*\Omega_Y^{[i]}(\log E)
        \longhookrightarrow \Omega_X^{[i]}
    \]
    is an isomorphism for every
    \[
        \max\{0,r-n\}\leq i\leq\min\{r,\dim X\}.
    \]
\end{enumerate}
In particular, if logarithmic extension fails for $i$-forms
on $X$, then it also fails for $r$-forms on
$X\times_k\mathbb{A}^n_k$ for every $i\leq r\leq i+n$.
\end{lem}

\begin{proof}
Set $d\coloneqq\dim X$.
We have the following Cartesian diagram:
\[
\begin{tikzcd}
    Y'
    \arrow[r,"q"]
    \arrow[d,"f'"']
    &
    Y
    \arrow[d,"f"]
    \\
    X'
    \arrow[r,"p"']
    &
    X,
\end{tikzcd}
\]
where the horizontal arrows are the natural projections.
Note that $E'$ is the reduced exceptional divisor of $f'$.

By the decomposition of logarithmic differential forms
on a product, we have
\[
    \Omega_{Y'}^{[r]}(\log E')
    \simeq
    \bigoplus_{i=\max\{0,r-n\}}^{\min\{r,d\}}
    \left(
        q^*\Omega_Y^{[i]}(\log E)
    \right)^{\oplus\binom{n}{r-i}}.
\]
Indeed, this decomposition holds on the product of
the snc locus of $(Y,E)$ with $\mathbb{A}^n_k$
and extends to the whole of $Y'$, since the pullback
of a reflexive sheaf by a smooth morphism is reflexive.

By flat base change, we obtain
\[
\begin{aligned}
    f'_*\Omega_{Y'}^{[r]}(\log E')
    &\simeq
    \bigoplus_{i=\max\{0,r-n\}}^{\min\{r,d\}}
    \left(
        f'_*q^*\Omega_Y^{[i]}(\log E)
    \right)^{\oplus\binom{n}{r-i}}\\
    &\simeq
    \bigoplus_{i=\max\{0,r-n\}}^{\min\{r,d\}}
    \left(
        p^*f_*\Omega_Y^{[i]}(\log E)
    \right)^{\oplus\binom{n}{r-i}}.
\end{aligned}
\]
Similarly, we have
\[
    \Omega_{X'}^{[r]}
    \simeq
    \bigoplus_{i=\max\{0,r-n\}}^{\min\{r,d\}}
    \left(
        p^*\Omega_X^{[i]}
    \right)^{\oplus\binom{n}{r-i}}.
\]

Under these identifications, the natural inclusion
\[
    f'_*\Omega_{Y'}^{[r]}(\log E')
    \longhookrightarrow \Omega_{X'}^{[r]}
\]
coincides with the direct sum of the natural inclusions
\[
    p^*\left(
        f_*\Omega_Y^{[i]}(\log E)
        \longhookrightarrow \Omega_X^{[i]}
    \right),
\]
each taken with multiplicity $\binom{n}{r-i}$.
This can be checked over the open locus of $X$
where $f$ is an isomorphism.

Since $p$ is faithfully flat, the former inclusion
is an isomorphism if and only if
\[
    f_*\Omega_Y^{[i]}(\log E)
    \longhookrightarrow \Omega_X^{[i]}
\]
is an isomorphism for every
$\max\{0,r-n\}\leq i\leq\min\{r,d\}$,
as desired.
\end{proof}

\begin{cor}\label{cor:counterexample}
Let $k$ be an algebraically closed field of characteristic $p>0$.
\begin{enumerate}
\item For every $d\geq 2p-1$, there exists an $F$-pure
      $d$-fold over $k$ on which logarithmic extension fails
      for $i$-forms for every $p-1\leq i\leq d-p$.
\item For every $d\geq 2p$, there exists a strongly $F$-regular
      $d$-fold over $k$ on which logarithmic extension fails
      for $i$-forms for every $p\leq i\leq d-p$.
\item For every $d\geq 3$, there exists an $F$-rational
      $d$-fold over $k$ on which logarithmic extension fails
      for $i$-forms for every $1\leq i\leq d-1$.
\item There exists an $F$-rational $3$-fold over $k$
      with an isolated singularity on which logarithmic
      extension fails for $2$-forms.
\end{enumerate}
\end{cor}

\begin{proof}
Assertions (1)--(3) follow from
Theorems~\ref{thm:counter F-pure},
\ref{thm:counter SFR}, and \ref{thm:couner F-ratinal 1},
respectively, by taking products with affine spaces
of dimensions $d-(2p-1)$, $d-2p$, and $d-3$,
respectively, and applying
Lemma~\ref{lem:log-extension-product}.
Here we use the fact that $F$-purity,
strong $F$-regularity, and $F$-rationality
are preserved under products with affine spaces.

Assertion (4) follows directly from
Theorem~\ref{thm:couner F-ratinal 2}.
\end{proof}

\bibliographystyle{alpha}
\bibliography{hoge}
\end{document}